\documentclass[11pt,a4paper]{article}

\usepackage{extension}
\usepackage[backend=biber,isbn=false,doi=true,eprint=false,giveninits=true,url=false]{biblatex}
\usepackage[blocks]{authblk}
\usepackage{thmtools}
\DeclareMathOperator*{\essinf}{ess\,inf}

\title{Metastability of a stochastic competitive model \\ with large phenotypic diversity}

\author[1]{Vincent Bansaye}
\author[1]{Vianney de la Salle
\thanks{Email: \texttt{vianney.de-la-salle@polytechnique.edu}}
}
\author[1]{Gaël Raoul
}
\affil[1]{{\small CMAP, École Polytechnique, CNRS, Institut
    polytechnique de Paris, Inria, Palaiseau, France.}}

\begin{document}
\maketitle

\begin{abstract}
    We study a measure-valued stochastic population model with non-local, density-dependent competition. The initial population size is of order $K$ and traits are spread over a continuous compact  space in finite dimension, resulting in a highly polymorphic initial population. We prove that the time needed for the process to escape a neighbourhood of the deterministic equilibrium grows exponentially fast with $K$.
    This extends classical results of metastability for finite-dimensional Markov processes to an infinite-dimensional setting.  The proof involves an interesting phase of reduction in phenotypic diversity and relies deeply on energy estimates. 
\end{abstract}


\tableofcontents
\section{Introduction and main results}

Individual-based stochastic models have become a central tool for describing the dynamics of biological populations. By explicitly modeling the behaviour of each individual, these models provide a microscopic description of the population and, under suitable scaling limits as the population size tends to infinity, give rise to deterministic equations governing the macroscopic dynamics \cite{EthierKurtz2005,Fournier_2004, bansaye2017}. Depending on the structure of the trait space, the limiting equation may take the form of an ordinary differential equation or an
integro-differential equation. The long-time behaviour of these deterministic models has itself been extensively studied, with particular emphasis on the characterisation of their equilibria and attractors. \\

This naturally raises the question of the interplay between the large-population and long-time limits. These two limiting procedures generally do not commute. A simple illustration is provided by the density-dependent logistic birth-and-death process $Z^K$, where $K$ denotes the population scaling parameter. For every fixed $K$, extinction occurs almost surely in finite time \cite{KarlinMcGregor1957Classification}. In contrast, on every finite time interval, the process converges as $K\rightarrow+\infty$ towards the solution of the logistic equation $x'=(b-d-cx)x$ whose steady state $(b-d)/c$, whenever it is positive, is globally attracting. The deterministic limit therefore predicts persistence, whereas the stochastic system eventually becomes extinct with probability one. This discrepancy reflects the metastable nature of the stochastic dynamics, here with an absorbing boundary leading to extinction and  quasi-stationary prior to extinction. We refer to the work of  Chazottes, Méléard and Collet for sharp estimates on  extinction time and quasi-stationarity  \cite{ChazotteColletMéléard2014, ChazotteColletMéléard2019}. See also Prodhomme \cite{Prodhomme} for a diffusion approximation around the
deterministic equilibrium,  on sub-exponential time scales. \\
A natural question is therefore to estimate the time required for the stochastic system to leave a neighbourhood of the deterministic equilibrium. Such exit-time estimates are a cornerstone of the Freidlin--Wentzell theory for finite-dimensional systems perturbed by small Brownian noise \cite{FreidlinWentzell2012}, and analogous results have subsequently been obtained for jump processes, see e.g. \cite{Champagnat2006,kratz:hal-01272004, Pardoux_Samegni-Kepgnou_2017} for multi-type birth-and-death processes.  \\

Beyond their intrinsic probabilistic interest, exit-time estimates also play a fundamental role in adaptive dynamics. Indeed, the derivation of the Trait Substitution Sequence relies on the assumption that the resident population remains close to its ecological equilibrium between two mutation events \cite{Champagnat2006,champagnat2013}. Since mutations are assumed to be rare, one must ensure that the time needed to leave the equilibrium neighbourhood is much larger than the typical waiting time for the appearance of a successful mutant. \\
A limitation of the classical adaptive dynamics framework is that it typically considers monomorphic resident populations, whereas natural populations often exhibit substantial phenotypic diversity. In the present work, we instead consider an initially highly polymorphic population, whose traits are distributed over a continuous trait space. The general measure-valued framework for approximation of large populations,   developed in \cite{Fournier_2004} and subsequent works,  already provides a law of large numbers on finite time intervals. As the population size tends to infinity, the stochastic process converges towards a deterministic equation, which is now an integro-differential equation rather than a finite-dimensional system.\\
It is in this highly polymorphic population setting that we establish exponential estimates on the exit time from a neighbourhood of the deterministic equilibrium. This raises interesting  issues  of metastability when the underlying dimension of the Markov process increases to infinity as $K$ tends to infinity. The stochastic model under consideration can be viewed as an infinite-dimensional generalization of the logistic birth-and-death process: birth and death rates depend on the individuals' traits, while competition is non-local and density-dependent.\\
Our approach follows Freidlin--Wentzell theory in infinite dimension.
 In the infinite-dimensional setting, a major difficulty becomes the  quantification of the attraction towards the stable equilibrium. The energy functional combined with a decomposition of the dynamics into three successive phases occurring on distinct time scales allows us to overcome this issue in our model. Let us mention \cite{tran2006,leman2015} for related works in infinite dimension, where the model enjoys more stability. In particular, in our case, the deterministic limiting  system is sensitive to the support of the initial condition. Besides, using energy allows for more quantitative  stability estimates. A natural continuation of this work
 would be to specify the exponential rate involved in exit through classical variational methods from large
deviation theory. In the finite-dimensional setting, such sharp exponential estimates are classical \cite{FreidlinWentzell2012,DemboZeitouni2010,kratz:hal-01272004}. We focus   in this paper  on lower-bounding the exit time, which provides a key part of the full picture. The characterisation of this time could be an interesting future work.\\

Let us now introduce the stochastic model and the notation used throughout the paper.
 We model an asexual population for which each individual has a phenotypic trait that is passed on to the lineage. There is no mutation in our model, and we assume that the space of traits $\mathcal{X}$ is a closed bounded subset of $\mathbb{R}^p$, for some $p \in \mathbb N$, such that the following condition holds:
 \begin{equation}\label{hyp:X}
\inf_{x\in\mathcal X}\inf_{0<r<1} r^{-p} \int_{\mathcal X} 1_{|x-y|\leq r}\,\mathrm{d}y>0, 
\end{equation}
 which is for instance satisfied if $\partial\mathcal X$ is $C^1$ and if $\mathcal X$ is the closure of an open set. Each individual reproduces or dies with some rate depending on their trait and the total population. We define the corresponding process as a density-dependent measure-valued Markov process, using the classic formalism of Fournier and Méléard,  see \cite{Fournier_2004}.\\
Let $M(\mathcal{X})$ denote the set of measures on $\mathcal{X}$ and consider the following subset of atomic measures to describe the population state $$\mathcal{M}^K:=\left\{\frac{1}{K}\sum_{i=1}^n\delta_{x_i}\;|\;n\in\mathbb{N},x_1,\dots,x_n\in\mathcal{X}\right\}.$$ For a population described by $\nu\in\mathcal{M}^K$, we define $x_i(\nu)\in\mathcal{X}$  the trait of individual $i\ge1$ such that $\nu=\frac{1}{K}\sum_{i=1}^n\delta_{x_i(\nu)}$ and $x_1(\nu)\preccurlyeq\dots\preccurlyeq x_n(\nu)$ with $\preccurlyeq$ an arbitrary total order on $\mathcal{X}$, e.g lexicographic order.
The  population dynamics is now modelled by the measured-valued stochastic process
$$\nu_t^K=\frac{1}{K}\sum_{i=1}^{N^K_t}\delta_{X_t^{K,i}}\text{ for }t\ge0,\quad\text{where }X_t^{K,i}=x_i(\nu_t^K).$$
For any  $t\geq 0$, the natural number $N^K_t=K\nu_t^K(\mathcal X)$ yields   the population size and $X_t^{K,i}$ is the trait of the individual $i$ at time $t$.
We introduce $b\;:\;\mathcal{X}\rightarrow\mathbb{R}_+$ and $d\;:\;\mathcal{X}\rightarrow\mathbb{R}_+$ giving respectively the intrinsic individual birth and death rates of an individual of trait $x\in\mathcal{X}$. No mutations occur and the newborns have the same traits as their parents. We also introduce the competitive kernel $c\;:\;\mathcal{X}\times\mathcal{X}\rightarrow \mathbb{R}_+$ which models the interaction between individuals :  $c(x,y)$ quantifies the impact of competition of one single individual of trait $y$ on one individual of trait $x$. We use also the cumulative effect $c[\nu](x)$ of individuals of population $\nu \in M(\mathcal{X})$ on a single individual of trait $x\in \mathcal{X}$,  $$c[\nu](x):=\int_\mathcal{X}c(x,y)\nu(\mathrm{d}y).$$
This term contributes to the individual
mortality rate and each individual with trait $x$ dies at rate $d(x)+c[\nu](x)$ when the population is $\nu$. Thus, we consider the jump Markov process $\nu^K$ whose transitions are given by
\begin{align*}
    \nu=\frac{1}{K}\sum_{i=1}^n\delta_{x_i} & \, \longrightarrow \,  \nu+\frac{1}{K}\delta_{x_j} \quad \text{at rate } b(x_j),\\
    \nu=\frac{1}{K}\sum_{i=1}^n\delta_{x_i}& \, \longrightarrow \,  \nu-\frac{1}{K}\delta_{x_j} \quad \text{at rate } d(x_j)+c[\nu](x_j),
\end{align*}
for any $j=1,\ldots,n$. We refer to Section \ref{subsec:stocproc} for details. We denote by 
$$a(x):=b(x)-d(x),$$ the individual growth rate for an individual with trait $x\in \mathcal X$.
As detailed in Section \ref{subsec:stocproc},  it is well known from \cite{Fournier_2004}
that such a density-dependent jump Markov process converges as $K\rightarrow+\infty$ for the Skorokhod topology, where $M(\mathcal X)$ is endowed with the narrow topology,   provided that the initial state $\nu_0^K$ converges to some measure $\xi_0$. The limiting system $\xi$ is deterministic and satisfies the following integro-differential equation: 
\begin{equation}\label{eq:EDP}
    \langle\xi_t,\phi\rangle=\langle\xi_0,\phi\rangle+\int_0^t\int_{\mathcal X} \phi(x)(a(x)-c[\xi_s](x))\xi_s(\mathrm{d}x) \mathrm{d}s,
\end{equation}
for all $t\ge0$ and any bounded measurable function $\phi$ from $\mathcal X$ to $\mathbb{R}$. When the solution can be written $\xi_t(\mathrm{d}x)=f_t(x)\mathrm{d}x$ with $f_t\in L^1(\mathcal{X})$ for all $t\ge0$, the previous system becomes
\begin{equation}\label{eq:EDP2}
\forall x\in\mathcal{X},\quad\partial_t f_t(x)=f_t(x)\left(a(x)-\int_\mathcal{X}c(x,y)f_t(y)\mathrm{d}y\right).
\end{equation}
We recognise a Lotka--Volterra type model, but here the trait space $\mathcal{X}$ is no longer finite.
Moreover Jabin and Raoul obtained in \cite{jabin:hal-00602077} the convergence of the solutions of this PDE to a measure $\bar\xi$ when the time goes to infinity, under certain assumptions that will be included in our framework. This measure $\bar\xi$ should be an \emph{Evolutionarily Stable Distribution} to ensure the attractiveness. The definition of an ESD is the following:
\begin{defi}\label{def:ESD}
A measure $\bar\xi\in M(\mathcal{X})$ is called an Evolutionarily Stable Distribution (ESD) of (\ref{eq:EDP}) if and only if:
\begin{equation}
\left\{\begin{array}{l}
	\forall x\in\mathrm{supp}(\bar \xi),\;a(x)-c[\bar \xi](x)=0,\\
	\forall x\in\mathcal{X},\; a(x)-c[\bar \xi](x)\le0.
\end{array}\right.
\end{equation}
\end{defi}

It is indeed a good candidate for being an attractor of the system as the first equality means that $\bar\xi$ is a steady solution of \eqref{eq:EDP}, while the second one can be interpreted as a condition to ensure that no mutant can invade. 
In our framework such an ESD $\bar\xi$ exists and is unique. We will furthermore suppose $\bar\xi$ to be of the form:
\[\bar\xi=\sum_{i=1}^n\bar u_i\delta_{\bar x_i}.\]
We thus expect our process $\nu_t^K$ to get close to this measure $\bar\xi$ and then stay in its neighbourhood for a long time. This is precisely what we show in our main result, giving additionally the time scales of the three phases involved.
\\

The main result of this paper can be summarized as follows. We assume  that the initial population $\nu_0^K$ converges to a nondegenerate limit. We prove that after reaching the neighbourhood of $\bar\xi$, the stochastic process remains close to this equilibrium, for the bounded-Lipschitz norm $\|.\|_\mathrm{BL}$ (see Section \ref{subsec:notations} for the definition), over exponential time scales. More precisely, for any $\delta>0$, there exists $C>0$ such that
\begin{equation}\label{mainresult-intro}
    \lim_{K\rightarrow+\infty}\mathbb P\left(\sup_{t\in [C, e^{K/C}]}\|\nu_t^K-\bar \xi\|_{\mathrm{BL}}\leq \delta\right)=1.
\end{equation}

Furthermore, the proximity to $\bar\xi$ will be quantified through the following energy:
\[
    \mathcal{E}(\mu):=\frac{1}{2}\int_\mathcal{X}\int_\mathcal{X}c(x,y)\left(\mu(\mathrm{d}x)-\bar\xi(\mathrm{d}x)\right)\left(\mu(\mathrm{d}y)-\bar\xi(\mathrm{d}y)\right)+\int_\mathcal{X}(c[\bar \xi](x)-a(x))\mu(\mathrm{d}x).
\]

In the setting we will focus on, this energy satisfies $\mathcal{E}(\nu)\ge 0$ for all $\nu\in M(\mathcal{X})$, and for any sequence of measures $(\mu_k)_k$: $\mathcal{E}(\mu_k)\rightarrow0$ if and only if $\|\mu_k-\bar\xi\|_{\mathrm{BL}}\rightarrow0$ (see Lemma \ref{lem:topo}-$(i)$).\\

Let us now briefly describe the three phases mentioned. During a first phase  on finite time interval $[0,T]$, the empirical distribution of $\nu_t^K$
converges  as $K$ grows
to the solution of \eqref{eq:EDP}. Moreover, we use energy dissipation estimates on the limiting PDE to prove that  
there is a constant $C>0$ such that for any $t\geq 3$, 
\begin{equation}\label{est:phase1}
    \mathbb{P}\left(\mathcal{E}\left(\nu_{t}^K\right)\le C\frac{\log(t)}{t}\right)\underset{K\rightarrow+\infty}{\longrightarrow}1.
\end{equation}
In particular, for any $\varepsilon>0$, there exists $\tau(\varepsilon)$ such that
for any $\tau\geq\tau(\varepsilon)$,   $\mathcal E(\nu_\tau^K)\leq  {\varepsilon}/{2}$, with probability going to $1$  as $K$ goes to infinity. \\
Then, we consider a time interval starting from $\tau(\varepsilon)$ with length of order $\log(K)$. For any $h>0$, let $\mathcal V_h$ be the following neighbourhood of $\{\bar x_1,\dots,\bar x_n\}$:
\begin{equation}\label{def:Vh}
    \mathcal{V}_h:=\bigcup_{i=1}^n B_h(\bar x_i),
\end{equation}
where $B_h(x)$ is the ball centered at $x$ with radius $h$, for the Euclidean norm $\|\cdot\|$ in $\mathbb{R}^p$. Starting from estimate \eqref{est:phase1}, we show that $\mathcal E(\nu_t^K)$ remains small for $t\in [\tau(\varepsilon),\tau(\varepsilon)+r\log(K)]$ for some $r>0$, and that the support of $\nu_t^K$ shrinks to a neighbourhood of $\mathrm{supp}(\bar\xi)$, thanks to the comparison with sub-critical branching processes. More precisely, for any $h>0$, there exists $r(h)>0$ such that  for any $\varepsilon$ small enough,
\[\mathbb{P}\left(\left\{\mathrm{supp}(\nu_{\tau(\varepsilon)+r(h)\log K}^K)\subset\mathcal{V}_h\right\}\cap\left\{\sup_{t\in\left[\tau(\varepsilon),\tau(\varepsilon)+r(h)\log K\right]}\mathcal{E}\left(\nu_t^K\right)\le\varepsilon\right\}\right)\underset{{K\rightarrow+\infty}}{\longrightarrow}1.\]
We are then ready to consider longer time scales $[\tau(\varepsilon)+r(h)\log (K),\exp(C K)]$). We can indeed now relate the dynamics of the population to a finite-dimensional stochastic Lotka--Volterra system describing the number of individuals in each ball $B_h(\bar x_i)$ for $i\in\{1,\dots,n\}$. Combining these different steps, we obtain in Theorem \ref{th:3phases} the following stability estimate 
\[\mathbb{P}\left(\sup_{t\in\left[\tau(\varepsilon),\exp(C_\varepsilon K)\right]}\mathcal{E}\left(\nu_t^K\right)\le\varepsilon\right)\underset{{K\rightarrow+\infty}}{\longrightarrow}1,\]
for some $C_\varepsilon>0$ only depending on $\varepsilon$ and not on $h$.
In particular, $\nu^K$ is close (up to $\varepsilon$) to the equilibrium  $\bar \xi$ on time interval $ [\tau(\varepsilon),\exp({C_\varepsilon K})]$ with probability going to $1$ as  $K$ becomes large enough. Furthermore, by dominating the total number of individuals $(K\nu_t^K(\mathcal{X}))_t$ by a logistic branching process, we know that extinction will occur before $\exp(\mathcal{O}(K))$ \cite{ChazotteColletMéléard2014}, so we can not do better than this scale.

\section{Preliminaries and first estimates}

\subsection{Spaces and norms}\label{subsec:notations}
Throughout the paper, we use the following notation:
\begin{itemize}
    \item $\|.\|$ is the Euclidean norm on $\mathbb{R}^p$ (with $\mathcal{X}\subset\mathbb{R}^p$) and
 $B_r(x):=\{y\in\mathbb{R}^p\;|\;\|y-x\|<r\}$ the ball centered in $x$ with radius $r$.
    \item $M(\mathcal{X})$ is the set of positive measures on $\mathcal{X}$; $M^s(\mathcal{X})$: the set of signed measures on $\mathcal{X}$;
 $ \mathcal{M}^K:=\left\{\frac{1}{K}\sum_{i=1}^n\delta_{x_i}\;|\;n\in\mathbb{N},x_1,\dots,x_n\in\mathcal{X}\right\}$ is the set of atomic measures we use for stochastic processes.
      \item $\|\mu\|_\mathrm{TV}:=|\mu|(\mathcal{X})$ for $\mu\in M^s(\mathcal{X})$.
    \item $W^{k,\infty}(\mathbb{R}^d)$: the usual Sobolev space of functions $f:\mathbb{R}^d\to\mathbb{R}$ whose weak derivatives up to order $k$ belong to $L^\infty(\mathbb{R}^d)$.
    \item $\|\varphi\|_{W^{1,\infty}}=\max\left(\|\varphi\|_{L^{\infty}},\max_{1\le i\le d}\|\partial_{x_i} \varphi\|_{L^{\infty}}\right)$ for $\varphi\in W^{k,\infty}(\mathbb{R}^d)$ ($d$ is then implicit but it will always represent either $p$ or $2p$).
    \item $\|\varphi\|_{W^{2,\infty}}=\max\left(\|\varphi\|_{L^{\infty}},\max_{1\le i\le d}\|\partial_{x_i} \varphi\|_{L^{\infty}},\max_{1\le i,j\le d}\|\partial^2_{x_ix_j} \varphi\|_{L^{\infty}}\right)$ for $\varphi\in W^{k,\infty}(\mathbb{R}^d)$.
\end{itemize}

Following e.g.  \cite{dobrushin1979vlasov,canizo2013measure,dudley1966convergence}, we consider the bounded-Lipschitz
distance, that can be seen as a generalization of the $W_1$-Wasserstein distance to general measures.
\begin{equation}\label{def:W1}
d_{\mathrm{BL}}(\mu,\nu):=\|\mu-\nu\|_{\mathrm{BL}}=\sup_{\| \varphi\|_{W^{1,\infty}}\le 1}\int_{\mathcal{X}}\varphi(\mathrm{d}\mu-\mathrm{d}\nu),
\end{equation}
where the test functions $\varphi$ are taken in $W^{1,\infty}(\mathbb{R}^p)$. Since $\mathcal X$ is compact, the topology induced by $d_{\mathrm{BL}}$, on $M(\mathcal X)$ is the narrow topology on $M(\mathcal X)$, and $(M(\mathcal X),d_{\mathrm{BL}})$ is a Polish space, see \cite{dudley1966convergence}, Theorem~1.

\subsection{Individual-based model and  large population limit}\label{subsec:stocproc}
Recall that $\mathcal{X}$ is a closed bounded subset of $\mathbb{R}^p$ satisfying \eqref{hyp:X}. 
\begin{ass}\label{ass:1} We make the following assumptions on the model parameters:
\begin{itemize}
\item[(i)] $b\in W^{1,\infty}(\mathbb{R}^p), \quad d\in W^{1,\infty}(\mathbb{R}^p),\quad c\in W^{2,\infty}(\mathbb{R}^{2p})$,
\item[(ii)] $\mathcal{O}:=\{x\in\mathcal{X}\;|\;b(x)-d(x)>0\}\neq \emptyset$,
\item[(iii)] $\underline{c}:=\inf_{x,y\in\mathcal{X}}c(x,y)>0$,
\item[(iv)] $\forall x,y\in\mathcal{X},\;c(x,y)=c(y,x)$,
\item[(v)] $\forall \mu\in M^s(\mathcal{X})\setminus\{0\},\;\int_{\mathcal X}\int_{\mathcal X} c(x,y)\mu(\mathrm{d}x)\mu(\mathrm{d}y)>0$.
\end{itemize}

\end{ass}

Assumptions $(iv)$ and $(v)$ ensure, in particular, that the energy  $\mathcal{E}$ is nonnegative. In general, competitive Lotka--Volterra systems such as \eqref{eq:EDP} may exhibit very complex dynamics when the number of competing traits is sufficiently large. Indeed, Smale \cite{smale1976differential} showed that high-dimensional competitive systems can produce complex dynamics; see also \cite{hirsch1988systems}. In contrast, Assumptions $(iv)$ and $(v)$ impose a strong stability structure on the competition and ensure a much simpler long-time dynamics: under suitable assumptions, on the initial distribution, solutions of \eqref{eq:EDP} converge to the unique ESD, see Definition~\ref{def:ESD} (we refer to Theorem 1.3 in \cite{jabin:hal-00602077}). As far as we know, the convergence of solutions to a unique equilibrium for the deterministic model \eqref{eq:EDP} is only known under Assumptions $(iv)-(v)$ and slight variations of these conditions: the symmetry assumption $(iv)$ can be relaxed \cite{jabin:hal-00602077}, and the convergence can also be obtained when $c(x,y)=c^1(x)c^2(y)$, even though the strict inequality of $(v)$ is then replaced by a non-strict inequality  \cite{mischler:hal-00363138}.\\
Assumption $(ii)$ requires that some traits have a positive intrinsic growth rate, i.e. a positive growth rate in the absence of competition, which is necessary for the persistence of the population. Indeed, if $a\leq 0$, the only ESD is the trivial one, namely $\bar\xi\equiv0$. Assumption $(iii)$ expresses that individuals of every trait experience competition for resources. Finally, the regularity assumptions in $(i)$ are technically required by the arguments developed below, but are also consistent with current biological knowledge. Fitness landscapes are typically modelled as smooth functions \cite{lande1983measurement,merila2001natural}. One mechanism contributing to such regularity is phenotypic variability: the genetically transmitted component of a trait (the \emph{breeding value}) does not determine the expressed \emph{phenotypic trait} exactly, due to environmental and other stochastic effects. Since selection acts on the expressed phenotype through individual fitness, including both viability and fecundity, this phenotypic variability tends to smooth the dependence of effective fitness on the breeding value.\\

We also present the following additional  assumption, which will allow us to obtain more quantitative estimates.

\begin{asss}\label{ass:1b} In addition to Assumption A.1, we may assume that there exists a function $\kappa_c\in L^1(\mathbb{R}^p)$ such that for all $x,y\in\mathbb{R}^p$ and for all $R>0$
\[c(x,y)=\kappa_c(x-y)\quad  \text{and} \quad \inf_{B_R(0)}\widehat \kappa_c \ge e^{- R^2}.\]

\end{asss}

Note that if \eqref{ass:1} holds and $c$ is of the form $c(x,y)=\kappa_c(x-y)$, then by the symmetry assumption \eqref{ass:1}$-(iv)$, $\kappa_c$ is an even function and its Fourier transform $\widehat \kappa_c$ is a real-valued function. Moreover the fact that $\widehat \kappa_c$ is positive when \eqref{ass:1b} holds, implies $(\ref{ass:1}-v)$.
$\newline$

We represent the population process $(\nu_t^K)_{t\geq 0}$ using Poisson point measures. We consider $K$ fixed and an initial condition of atomic measure with finite mass, i.e. $\nu_0^K \in \mathcal M^K$ a.s.
 Let $N_1$ and $N_2$ be two independent Poisson point measures on $\mathbb{R}_+\times\mathbb{N}^*\times\mathbb{R}_+$ with the same intensity measure $$q(\mathrm{d}s,\mathrm{d}i,\mathrm{d}\theta)=\mathds{1}_{\{s\geq0,\theta\geq0\}}\mathrm{d}s\left(\sum_{k\in\mathbb{N}^*}\delta_k(\mathrm{d}i)\right)\mathrm{d}\theta.$$ We also assume that these Poisson point measures are independent of the initial value $\nu_0^K$. 
 The process $(\nu_t^K)_{t\ge0}$ is the unique strong solution in $\mathbb{D}([0,\infty),\mathcal{M}^K)$ of the following SDE :
  \begin{align}
    \nu_t^K=\nu_0^K&+\frac{1}{K}\left(\int_0^t\int_{\mathbb{N}^*}\int_0^\infty \delta_{X_{s^-}^{K,i}}\mathds{1}_{\left\{i\leq N_{s^-}^K,\;\theta\leq b\left(X_{s^-}^{K,i}\right)\right\}}N_1(\mathrm{d}s,\mathrm{d}i,\mathrm{d}\theta)\right)\label{def:stocproc}\\
        &- \frac{1}{K}\left(\int_0^t\int_{\mathbb{N}^*}\int_0^\infty \delta_{X_{s^-}^{K,i}}\mathds{1}_{\left\{i\leq N_{s^-}^K,\;\theta\leq d\left(X_{s^-}^{K,i}\right)+c\left[\nu_{s^-}^K\right]\left(X_{s^-}^{K,i}\right)\right\}}N_2(\mathrm{d}s,\mathrm{d}i,\mathrm{d}\theta)\right)\notag,
    \end{align}
     for $t\geq 0$ a.s.
The existence of a solution well defined on $\mathbb R_+$ is a classical consequence of the fact that the individual birth rates are bounded. Indeed, we can dominate the number of individuals by a single-type branching process, with finite first moment, thus preventing the accumulation of jumps on finite time intervals. Pathwise uniqueness comes from the fact that trajectories are constant between two jumps and jumps are given by the Poisson measures, see \cite{bansaye2017} Section 6.3, and Section 6.4 for an algorithmic construction of the process. We also refer to \cite{Ikeda-Watanabe}, for more general result on the existence and uniqueness of such processes.\\

We  give now the semimartingale decomposition of $\Phi(\nu_t^K)$ for any locally bounded function $\Phi$ from $M(\mathcal{X})$ to $\mathbb{R}$. For that purpose, we proceed by localisation. Denoting by $M_m(\mathcal{X})$ the set of measures on $\mathcal{X}$ whose mass is bounded by $m$, we thus introduce the stopping time
\begin{equation}\label{eq:TmK}
    T_m^K:=\inf\{t\ge 0\;|\;\langle \nu_t^K,1\rangle\ge m\}=\inf\{t\ge 0\;|\; \nu_t^K \not\in M_m(\mathcal{X}) \}.
\end{equation}
\begin{prop} \label{prop:decompsemimart}
Let $m\geq 0$  and $\Phi$ be a real valued measurable function on $M(\mathcal{X})$, which is bounded on
 $M_{m+1}(\mathcal{X})$.
Then, a.s. for any $t\geq 0$,
\begin{equation}\label{eq:decompPhi}
   \Phi(\nu_t)=\Phi(\nu_0^K)+\int_0^t L^K\Phi(\nu_s^K)\mathrm{d}s+M_t^{K,\Phi},
\end{equation}
where $(M_{t\wedge T_m^K}^{K,\Phi})_{t\ge0}$ is a martingale and $L^K$ the infinitesimal generator given by:
\begin{align}
    &L^K\Phi(\nu)\nonumber\\
    &=\int_{\mathcal{X}}\left\{\left(\Phi\left(\nu+\frac{\delta_{x}}{K}\right)-\Phi(\nu)\right)b(x)+\left(\Phi\left(\nu-\frac{\delta_{x}}{K}\right)-\Phi(\nu)\right)\left(d(x)+c[\nu](x)\right) \right\}K\nu(\mathrm{d}x).\label{inf-gen}
\end{align}
\end{prop}

\begin{proof}
    We first introduce the shorthand notation
\[
\Delta_i^\pm\Phi(\nu_s^K)
=
\Phi\!\left(\nu_s^K\pm\frac1K\delta_{X_s^{K,i}}\right)-\Phi(\nu_s^K).
\]
From Definition~\ref{def:stocproc}, we have a.s. for every $t\ge0$,
\begin{align*}
\Phi(\nu_t^K)
={}&
\Phi(\nu_0^K)+\int_0^t\!\!\int_{\mathbb N^*}\!\!\int_0^\infty
\Delta_i^+\Phi(\nu_{s^-}^K)
\mathds 1_{\{i\le N_{s^-}^K,\,
\theta\le b(X_{s^-}^{K,i})\}}
\,N_1(\mathrm ds,\mathrm di,\mathrm d\theta)\\
&+\int_0^t\!\!\int_{\mathbb N^*}\!\!\int_0^\infty
\Delta_i^-\Phi(\nu_{s^-}^K)
\mathds 1_{\{i\le N_{s^-}^K,\,
\theta\le d(X_{s^-}^{K,i})
+c[\nu_{s^-}^K](X_{s^-}^{K,i})\}}
\,N_2(\mathrm ds,\mathrm di,\mathrm d\theta).
\end{align*}
Using the compensated Poisson measures $\tilde N_j$, we obtain
\[
\Phi(\nu_t^K)
=
\Phi(\nu_0^K)
+D_t^{K,\Phi}
+M_t^{K,\Phi},
\]
where the finite variation part is well defined a.s. for any $t\geq 0$ (recall that there is no accumulation of jumps on finite time intervals)
 \begin{align*}
D_t^{K,\Phi}
=&
\int_0^t\!\!\int_{\mathbb N^*}\!\!\int_0^\infty
\Delta_i^+\Phi(\nu_{s}^K)
\mathds 1_{\{i\le N_{s}^K,\,
\theta\le b(X_{s}^{K,i})\}}
\,q(\mathrm ds,\mathrm di,\mathrm d\theta)\\
&+
\int_0^t\!\!\int_{\mathbb N^*}\!\!\int_0^\infty
\Delta_i^-\Phi(\nu_{s}^K)
\mathds 1_{\{i\le N_{s}^K,\,
\theta\le d(X_{s}^{K,i})
+c[\nu_{s}^K](X_{s}^{K,i})\}}
\,q(\mathrm ds,\mathrm di,\mathrm d\theta)=\int_0^t L^K\Phi(\nu_s^K) \mathrm ds,
\end{align*}
since summing over $i\leq N_s^K$ amounts to integrating over $K\nu_s^K$. Similarly, writing  $\tilde N_j:=N_j-q$ for $j\in\{1,2\}$ for the compensated measures, the martingale part can be written as
\begin{align}
M_t^{K,\Phi}
={}&
\int_0^t\!\!\int_{\mathbb N^*}\!\!\int_0^\infty
\Delta_i^+\Phi(\nu_{s^-}^K)
\mathbf 1_{\{i\le N_{s^-}^K,\,
\theta\le b(X_{s^-}^{K,i})\}}
\,\tilde N_1(\mathrm ds,\mathrm di,\mathrm d\theta)\nonumber\\
&+
\int_0^t\!\!\int_{\mathbb N^*}\!\!\int_0^\infty
\Delta_i^-\Phi(\nu_{s^-}^K)
\mathbf 1_{\{i\le N_{s^-}^K,\,
\theta\le d(X_{s^-}^{K,i})
+c[\nu_{s^-}^K](X_{s^-}^{K,i})\}}
\,\tilde N_2(\mathrm ds,\mathrm di,\mathrm d\theta). \label{expremartincomp}
\end{align}
It remains to check that
$(M_{t\wedge T_m^K}^{K,\Phi})_{t\ge0}$ is indeed a martingale. It is classical thanks  to the localisation $T_m^K$.
Indeed, for every $s\le T_m^K$,
\[
\left(
\nu_{s^-}^K,\,
\nu_{s^-}^K+\frac1K\delta_{X_{s^-}^{K,i}} \, ,\,
\nu_{s^-}^K-\frac1K\delta_{X_{s^-}^{K,i}}
\right)
\in M_{m+1}(\mathcal X)^3,
\]
so that
\[
\max\bigl(
|\Delta_i^+\Phi(\nu_{s^-}^K)|,\,
|\Delta_i^-\Phi(\nu_{s^-}^K)|
\bigr)
\le
2\sup_{M_{m+1}(\mathcal X)}|\Phi|.
\]
Furthermore, for all $s\le T_m^K$,
\begin{align*}
&[0, N_{s^-}^K]\times[0, b(X_{s^-}^{K,i})]
\times
[0, d(X_{s^-}^{K,i})
+c[\nu_{s^-}^K](X_{s^-}^{K,i})] \\
&\qquad \qquad \qquad \qquad \subset
[0, K(m+1)]\times [0,\|b\|_{L^\infty}]\times [0,
\|d\|_{L^\infty}
+(m+1)\|c\|_{L^\infty}].
\end{align*}
Adding that
\[
q\!\left(
[0,t]\times[0,K(m+1)]\times
[0,\|b\|_{L^\infty}+\|d\|_{L^\infty}+(m+1)\|c\|_{L^\infty}]
\right)
<\infty,
\]
the integrands are integrable with respect to the intensity measure $q$. We get that\\
$(M_{t\wedge T_m^K}^{K,\Phi})_{t\ge0}$
is a martingale, see, e.g.,
\cite[Chapter~II, Section~3]{Ikeda-Watanabe}.
\end{proof}

\subsection{Evolutionarily Stable Distribution and energy estimates}
We recall that the notion of Evolutionarily Stable Distribution (ESD) is defined in Definition \ref{def:ESD}. The existence of this  ESD has been obtained in \cite{Raoul2009},  see Propositions 1, 2 and 3  therein, with
 assumptions that are satisfied by  \eqref{ass:1} \textit{(i), (ii),(iii)}. Thus the existence of an ESD is guaranteed in our framework. Furthermore, as shown in \cite{jabin:hal-00602077} (Theorem 1.3), under assumption \eqref{ass:1}, there exists at most one ESD. From now $\bar\xi$ will always denote the unique ESD of (\ref{eq:EDP}).
We further make the following 
 assumptions on the Dirac form of this ESD :
\begin{ass}\label{ass:2}We assume:
\begin{itemize}
    \item[(i)]$\displaystyle\bar\xi=\sum_{i=1}^n \bar{u}_i\delta_{\bar x_i}\quad \mathrm{with}\;(\bar x_i)_{1\le i\le n}\in \mathcal{X}^n\;\mathrm{pairwise}\;\mathrm{distinct}\;\mathrm{and}\;(\bar{u}_i)_{1\le i\le n}\in(\mathbb{R}_+^*)^n,\;n\in\mathbb{N}^*,$
    \item[(ii)] $\forall x\in\mathcal{X}\setminus\mathrm{supp}(\bar\xi),\;a(x)-c[\bar\xi](x)<0.$
\end{itemize}
\end{ass}
We exhibit in Section \ref{sec:Simu} parameters satisfying this new assumption (\ref{ass:2}.$i$), which we use for simulations. More generally, 
this condition is expected in many situations. It is thus numerically observed in  \cite{jabin:hal-00602077,mischler:hal-00363138}, see also   \cite{Gyllenberg2005},  \cite{Doebeli_2006,mischler:hal-00363138} for more biological arguments. Besides,  Perthame, Mirrahimi and Wakano established in \cite{mirrahimi:hal-00566888} the concentration around well-separated traits in the case of a chemostat-like model with continuous traits for both species and resources.
However, there are some cases where the ESD admits a density with respect to Lebesgue: for example if $\mathcal{X}=\mathbb R$ and $a$ and $c$ Gaussian, see e.g. \cite{jabin:hal-00602077,mischler:hal-00363138}. In this case the ESD $\bar \xi$ is also a Gaussian.\\
Assumption (\ref{ass:2}.$ii$) is here to avoid special cases in Definition \ref{def:ESD} with criticality $a-c[\bar \xi]=0$ outside the support of equilibrium. It allows for coupling with subcritical branching processes in the second phase.\\

From now, we will use a scalar product on $M^s(\mathcal X)$ induced by the kernel $c$ (thanks to Assumption (\ref{ass:1}.$iv$-$v$)). It is given by:
$$\langle\nu,\mu\rangle_c:=\int_{\mathcal{X}^2}c(x,y)\nu(\mathrm{d}x)\mu(\mathrm{d}y),$$
and the corresponding norm is $$\|\mu\|_c:=\left(\int_{\mathcal{X}^2}c(x,y)\mu(\mathrm{d}x)\mu(\mathrm{d}y)\right)^{\frac{1}{2}}.$$
We also extend these notations for $L^1$ functions: for instance, $\langle f,g\rangle_c=\int_{\mathcal{X}^2}c(x,y)f(x)g(y)\mathrm{d}x\mathrm{d}y.$\\
Following \cite{jabin:hal-00602077} and the Introduction,  we introduce the \textit{energy of the system} $\mathcal{E}(\mu)$ :
\begin{equation}
    \mathcal{E}(\mu):=\frac{1}{2}\|\mu-\bar \xi\|_c^2+\int_\mathcal{X}(c[\bar \xi](x)-a(x))\mu(\mathrm{d}x),\label{def:energy}
\end{equation}
for $\mu\in M(\mathcal{X})$. In particular, since $\bar\xi$ is an ESD, we observe that for $\mu\in M(\mathcal{X})$, the integrand of the second term is non-negative. Then  $\mathcal{E}(\mu)\ge0$ and
\begin{equation}\label{eq:Egeqc}
\forall \mu\in M(\mathcal X),\qquad \|\mu-\bar\xi\|_c^2\le 2 \mathcal E(\mu).
\end{equation}
Furthermore, we have $\mathcal{E}(\mu)=0$ if and only if $\mu=\bar \xi$. This energy will allow us to quantify the proximity of a measure $\mu$ to the ESD $\bar \xi$.  From \cite{jabin:hal-00602077}, we know that $\mathcal{E}(\xi_t)$ is nonincreasing, where $\xi_t$ is the deterministic limit process, solution of (\ref{eq:EDP}). Under some assumptions it has also been proved  that this quantity tends to $0$ as $t\rightarrow+\infty$, see  Section \ref{subsec:phase1} for details. \\

We show in the proposition below that $(\mathcal{E}(\nu_t^K))_t$ is a perturbed supermartingale and give the corresponding  decomposition, which will be used later.
\begin{prop}\label{prop:evolE0}For all $t_0\ge0$ and $t\ge t_0$, we have:
\begin{equation}\label{eq:evolE0}
\mathcal{E}(\nu_t^K)=\mathcal{E}(\nu_{t_0}^K)-\int_{t_0}^t \left(D(\nu_s^K)-\frac{1}{K}R(\nu_s^K)\right)\mathrm{d}s+\left(M_t^K-M_{t_0}^K\right),
\end{equation}
where, for $\nu\in M(\mathcal{X})$,
\begin{align*}
D(\nu)&:=\int_\mathcal{X}(a(x)-c[\nu](x))^2\nu(\mathrm{d}x)\ge0, \qquad 
R(\nu):=\frac{1}{2}\int_\mathcal{X}(b(x)+d(x)+c[\nu](x))c(x,x)\nu(\mathrm{d}x).
\end{align*}
and for any $m\geq 0$, $(M_{t\wedge T_m^K}^K)_{t\ge0}$ is a martingale. Moreover
\begin{equation}\label{def:MtK}
M_t^K=\sum_{1\leq j,k\leq 2}\int_0^t\int_\mathbb{N}\int_0^\infty
H_{i,\theta}^{(j,k)}(\nu_{s-}^K) \tilde N_j(\mathrm{d}s,\mathrm{d}i,\mathrm{d}\theta),
\end{equation}
where
\begin{align*}
H_{i,\theta}^{(1,1)}(\nu)&=-\frac{1}{K}\left(a(x_i)-c[\nu](x_i)\right)\mathds{1}_{\left\{i\leq n,\;\theta\leq b\left(x_i\right)\right\}}, \quad H_{i,\theta}^{(1,2)}(\nu)=\frac{1}{2K^2}c(x_i,x_i)\mathds{1}_{\left\{i\leq n,\;\theta\leq b\left(x_i\right)\right\}},\\
H_{i,\theta}^{(2,1)}(\nu)&=\frac{1}{K}\left(a(x_i)-c[\nu](x_i)\right)\mathds{1}_{\left\{i\leq n,\;\theta\leq d\left(x_i\right)+c\left[\nu\right]\left(x_i\right)\right\}},\\ \quad H_{i,\theta}^{(2,2)}(\nu)&=\frac{1}{2K^2}c(x_i,x_i)\mathds{1}_{\left\{i\leq n,\;\theta\leq d\left(x_i\right)+c\left[\nu\right]\left(x_i\right)\right\}}.
\end{align*}
for any $x_1\preccurlyeq\dots\preccurlyeq x_n \in \mathcal X$  and $\nu=\frac{1}{K}\sum_{i=1}^n \delta_{x_i}$.

\end{prop}

\begin{proof}
W.l.o.g., we consider $t_0=0$. First, we rewrite the expression of $\mathcal{E}(\mu)$ for all $\mu\in M(\mathcal{X})$:
\begin{align}
\mathcal{E}(\mu)&=\frac{1}{2}\|\mu-\bar \xi\|_c^2-\int_\mathcal{X}(a(x)-c[\bar \xi](x))\mu(\mathrm{d}x)\notag\\
			&=\frac{1}{2}\|\mu\|_c^2-\int_\mathcal{X}c[\bar\xi](x)\mu(\mathrm{d}x)+\frac{1}{2}\|\bar\xi\|_c^2-\int_\mathcal{X}(a(x)-c[\bar \xi](x))\mu(\mathrm{d}x)\notag\\	&=\frac{1}{2}\|\bar\xi\|_c^2-\int_\mathcal{X}a(x)\mu(\mathrm{d}x)+\frac{1}{2}\|\mu\|_c^2.\label{eq:expr2E}
\end{align}
From this, we can firstly observe that $\mathcal{E}$ is locally bounded:
for $m>0$ any $\nu\in M_m(\mathcal{X})$, we have
$$|\mathcal{E}(\nu)|\le\frac{1}{2}\|\bar \xi\|_c^2+\|a\|_{L^\infty} m+\frac{1}{2}\|c\|_\infty m^2.$$
Then by Proposition \ref{prop:decompsemimart}, we have:
 $$\forall t\ge0,\;\mathcal{E}(\nu_t^K)=\mathcal{E}(\nu_0^K)+\int_0^tL^K\mathcal{E}(\nu_s^K)\mathrm{d}s+M_t^{K,\mathcal{E}},$$
 where $M^{K}:=M^{K,\mathcal{E}}$ and
 $(M_{t\wedge T_m^K}^{K})_{t\ge0}$ is a martingale and $L^K\mathcal{E}$ is given by:
\begin{equation}\label{eq:LKEpassimplifié}
    L^K\mathcal E(\nu)=\int_{\mathcal{X}}\left\{\left(\mathcal{E}\left(\nu+\frac{\delta_{x}}{K}\right)-\mathcal{E}(\nu)\right)b(x)+\left(\mathcal{E}\left(\nu-\frac{\delta_{x}}{K}\right)-\mathcal{E}(\nu)\right)d(x,\nu) \right\}K\nu(\mathrm{d}x),
\end{equation}
where we use the notation $d(x,\nu)=d(x)+c[\nu](x)$ for convenience.
Now we need to compute explicitly $\mathcal{E}\left(\nu\pm\frac{1}{K}\delta_x\right)-\mathcal{E}(\nu)$ for all $\nu\in M(\mathcal{X}),\;x\in\mathcal{X}$.
For this, we use again  \eqref{eq:expr2E} to derive for all $(\mu,\mu')\in M(\mathcal{X})\times M^s(\mathcal X)$ such that $\mu+\mu'\in M(\mathcal X)$:
\begin{align*}
\mathcal{E}(\mu+\mu')&=\mathcal{E}(\mu)-\int_\mathcal{X}a(x)\mu'(\mathrm{d}x)+\langle \mu,\mu'\rangle_c+\frac{1}{2}\|\mu'\|_c^2\\					&=\mathcal{E}(\mu)-\int_\mathcal{X}a(x)\mu'(\mathrm{d}x)+\int_\mathcal{X}c[\mu](x)\mu'(\mathrm{d}x)+\frac{1}{2}\|\mu'\|_c^2	\\			&=\mathcal{E}(\mu)-\int_\mathcal{X}(a(x)-c[\mu](x))\mu'(\mathrm{d}x)+\frac{1}{2}\|\mu'\|_c^2.
\end{align*}
In particular for all $\nu\in M(\mathcal{X})$ and all $x_0\in\mathcal{X}$, we have:
\begin{equation}\label{eq:sautsE}
\mathcal{E}\left(\nu\pm\frac{1}{K}\delta_{x_0}\right)=\mathcal{E}(\nu)\mp\frac{1}{K}(a(x_0)-c[\nu](x_0))+\frac{1}{2K^2}c(x_0,x_0).
\end{equation}
Notice that if $a(x_0)>c[\nu_{t^-}^K](x_0)$, that is if an individual of trait $x_0$ is more likely to reproduce than it is to die, then \eqref{eq:sautsE} implies that the energy $\mathcal{E}\left(\nu_{t^-}^K\right)$ tends to decrease, and a similar observation can be made if $a(x_0)<c[\nu_{t^-}^K](x_0)$.
Let us now plug \eqref{eq:sautsE} into \eqref{eq:LKEpassimplifié}:
\begin{align*}
L^K\mathcal{E}(\nu)&=\int_{\mathcal{X}}\left(-\frac{1}{K}(a(x)-c[\nu](x))+\frac{1}{2K^2}c(x,x)\right)b(x)K\nu(\mathrm{d}x)\\
&\quad +\int_{\mathcal{X}}\left(\frac{1}{K}(a(x)-c[\nu](x))+\frac{1}{2K^2}c(x,x)\right)d(x,\nu) \, K\nu(\mathrm{d}x)\\
&=-\int_{\mathcal{X}}(a(x)-c[\nu](x))(b(x)-d(x,\nu))\nu(\mathrm{d}x)\\
&\quad +\frac{1}{2K}\int_{\mathcal{X}}c(x,x)(b(x)+d(x,\nu))\nu(\mathrm{d}x)=-D(\nu)+\frac{1}{K}R(\nu).
\end{align*}
Finally writing $Q_t=[0,t]\times \mathbb{N}\times[0,\infty)$ and $\lambda_i(\nu_{s^-}^K)=a(X_{s^-}^{K,i})-c[\nu_{s^-}^K](X_{s^-}^{K,i})$ for convenience, we use \eqref{expremartincomp} and \eqref{eq:sautsE} and get
\begin{align*}
M_t^K:=&-\frac{1}{K}\int_{Q_t} \left(\lambda_i(\nu_{s^-}^K)-\frac{1}{2K}c(X_{s^-}^{K,i},X_{s^-}^{K,i})\right)\mathds{1}_{\left\{i\leq N_{s^-}^K,\;\theta\leq b\left(X_{s^-}^{K,i}\right)\right\}}\tilde N_1(\mathrm{d}s,\mathrm{d}i,\mathrm{d}\theta)\\
	&+\frac{1}{K}\int_{Q_t} \left(\lambda_i(\nu_{s^-}^K)+\frac{1}{2K}c(X_{s^-}^{K,i},X_{s^-}^{K,i})\right)\mathds{1}_{\left\{i\leq N_{s^-}^K,\;\theta\leq d\left(X_{s^-}^{K,i},\nu_{s^-}^K\right)\right\}}\tilde N_2(\mathrm{d}s,\mathrm{d}i,\mathrm{d}\theta).
\end{align*}
which provides the expected expression  \eqref{def:MtK} and ends the proof.
\end{proof}
We end this section by mentioning the following Lemma which will be useful for estimating perturbations on the energy $\mathcal{E}$ and its drift $D$.
\begin{lem}\label{lem:lipschitz}
Assume \eqref{ass:1}.  There exists $C>0$ such that for any  $m>0$ and  $\nu,\mu\in M_m(\mathcal{X})$,
\begin{align*}
	&|\mathcal{E}(\nu)-\mathcal{E}(\mu)|\le C(1+m)\|\nu-\mu\|_{\mathrm{BL}}, \qquad |D(\nu)-D(\mu)|\le C(1+m)^2 \, \|\nu-\mu\|_{\mathrm{BL}}.
\end{align*}

\end{lem}
\begin{proof}[Proof of Lemma \ref{lem:lipschitz}]
	From Definition \eqref{def:energy} of $\mathcal{E}(\nu)$, we have:
	\begin{align*}
	|\mathcal{E}(\nu)-\mathcal{E}(\mu)|&\le \left|\int_\mathcal{X}(a(x)-c[\bar \xi](x))(\nu(\mathrm{d}x)-\mu(\mathrm{d}x))\right|+\frac{1}{2}\left|\|\nu-\bar \xi\|_c^2-\|\mu-\bar \xi\|_c^2\right|.
	\end{align*}
	For the first term, use Definition \eqref{def:W1} of $\|\nu-\mu\|_{\mathrm{BL}}$ and add that for any $\xi\in M(\mathcal{X})$,\\  $\|c[\xi]\|_{W^{1,\infty}}\le \| c\|_{W^{1,\infty}} \xi(\mathcal X)$:
	\begin{align*}
	\left|\int_\mathcal{X}(a(x)-c[\bar \xi](x))(\nu(\mathrm{d}x)-\mu(\mathrm{d}x))\right|
	&\le \| a-c[\bar\xi] \|_{W^{1,\infty}} \|\nu-\mu\|_{\mathrm{BL}}\\
	&\le (\|a\|_{W^{1,\infty}}+\|c\|_{W^{1,\infty}}\bar\xi(\mathcal X))\|\nu-\mu\|_{\mathrm{BL}}. 
	\end{align*}
For the second term 
using polarisation formula, we have:
 	\begin{align*}
 \|\nu-\bar \xi\|_c^2-\|\mu-\bar \xi\|_c^2&=\langle(\nu-\bar \xi)+(\mu-\bar \xi),(\nu-\bar \xi)-(\mu-\bar \xi)\rangle_c\\
 	&=\int_\mathcal{X} (c[\nu-\bar \xi](x)+c[\mu-\bar \xi](x))(\nu(\mathrm{d}x)-\mu(\mathrm{d}x)).
	\end{align*}
 Using again $\|c[\xi]\|_{W^{1,\infty}}\le \| c\|_{W^{1,\infty}} \xi(\mathcal X)$ yields
 	\begin{align*}
 	    \left|\|\nu-\bar \xi\|_c^2-\|\mu-\bar \xi\|_c^2\right|&\le \left(\|c[\nu]\|_{W^{1,\infty}}+ \|c[\mu]\|_{W^{1,\infty}} +2\|c[\bar\xi]\|_{W^{1,\infty}}\right)  \|\nu-\mu\|_{\mathrm{BL}}\\
 	    &\leq 2(m+\bar\xi(\mathcal X))\| c\|_{W^{1,\infty}}\|\nu-\mu\|_{\mathrm{BL}}.
 	\end{align*}
 	for any $\mu,\nu\in M_m(\mathcal{X})$, which concludes the proof for $\mathcal E$.\\

	We use similar arguments to prove that $D$ is Lipschitz with respect to $\|.\|_{\mathrm{BL}}$. By definition of $D(\nu)$ and the triangle inequality, 
	\begin{align*}
	|D(\nu)-D(\mu)|&\le \left|\int_\mathcal{X}(a(x)-c[\nu](x))^2(\nu(\mathrm{d}x)-\mu(\mathrm{d}x)\right|\\
	&\quad +\left|\int_\mathcal{X}\left[(a(x)-c[\nu](x))^2-(a(x)-c[\mu](x))^2\right]\mu(\mathrm{d}x)\right|.
	\end{align*}
The first term on the right hand side is smaller than
$	\|(a-c[\nu])^2\|_{W^{1,\infty}}\|\nu-\mu\|_{\mathrm{BL}}$. Using the inequality $\|\varphi^2\|_{W^{1,\infty}}\le 2\|\varphi\|_{W^{1,\infty}}^2$, we get $\|(a-c[\nu])^2\|_{W^{1,\infty}}\le 2\left(\|a\|_{W^{1,\infty}}+\|c\|_{W^{1,\infty}}m\right)^2$.

For the second term we factorize the integrand and use $\|c[\nu-\mu]\|_{L^\infty}\le \|c\|_{W^{1,\infty}}\|\nu-\mu\|_{\mathrm{BL}}$, recalling Definition \eqref{def:W1}. At the end of the day the second term is then upper bounded by $2(\|a\|_{L^\infty}+\|c\|_{L^\infty} m)\|c\|_{W^{1,\infty}}\|\nu-\mu\|_{\mathrm{BL}}m$, which concludes.
\end{proof}

\section{Successive phases of population evolution}
\subsection{Main result}

This section and the strategy of the proof is organised  as follows. After a time horizon independent of $K$ called \emph{phase $1$},  the population reaches a low energy level, see Section \ref{subsec:phase1}. Let us  recall here that we assume in \eqref{ass:2} that $\bar\xi=\sum_{i=1}^n\bar u_i\delta_{\bar x_i}$, with $\bar x_i\in{\mathcal X}$ for $i\in\{1,\dots,n\}$. Then the support of our process shrinks to a neighbourhood of $\{\bar x_1,\dots,\bar x_n\}$ in a time of order $\log K$, that is the support will be included in $\mathcal{V}_h$, defined in \eqref{def:Vh},  for some small $h>0$.
Moreover, during that time interval, called \emph{phase 2}, the energy of the system $\mathcal E(\nu_t^K)$, remains small, see Section \ref{concentration}. Finally, we prove that population keeps these properties (small energy and support in $\mathcal V_h$) for a long time interval, until  $t=e^{CK}$. It corresponds to \emph{phase 3} and we refer to Section \ref{subsec:phase3}. \\

\begin{ass}\label{ass:3} We work with the following assumptions on the initial condition:
\begin{itemize}
    \item[(i)] $(\nu_0^K)_K$ converges in law for the weak topology on $M(\mathcal{X})$ to a deterministic,
    \item[(ii)] $\xi_0=f_0(x)\mathrm{d}x$ with $f_0\in L^1(\mathcal{X})\cap L^{\infty}(\mathcal X)$, measure $ \xi_0\in M(\mathcal{X})$,
    \item[(iii)]$\displaystyle\liminf_{r\rightarrow0}\essinf _{\omega_r}f_0>0,\quad\text{where }\omega_r=\left\{x\in\mathcal{X},\;\inf_{y\in \mathrm{supp}(\bar \xi)}\|x-y\|<r\right\}$.
\end{itemize}
\end{ass}

The convergence of initial condition in
$(i)$ will be involved (and necessary) to make  $\nu^K$  converge to the deterministic process $\xi$ in the first phase. Assumptions  $(ii)$, $(iii)$ are mainly technical assumptions made in \cite{jabin:hal-00602077} to ensure the convergence of $\xi_t$ to $\bar \xi$ through a control of the energy. Note that assumption (\ref{ass:3}.$iii$) morally states that we should find mass initially on $\mathrm{supp}(\bar\xi)$, which is natural if we aim to establish the convergence to $\bar\xi$ while our process is a pure selection without any mutations.

We use the following notation:
 $$\mathcal{B}_\theta:=\{\mu\in M(\mathcal{X})\;|\;\mathcal{E}(\mu)\le\theta\}\quad\text{for }\theta>0.$$

Recall from \eqref{def:Vh} that we write $\mathcal{V}_h=\bigcup_{i=1}^n B_h(\bar x_i)$ the $h$ neighbourhood of the equilibrium. We furthermore define
\begin{equation}\label{def:alpha_h}
\alpha_h:=-\sup_{\mathcal{X}\setminus\mathcal{V}_h}(a-c[\bar\xi]).
\end{equation}
Note that by \eqref{ass:2} and the compactness of $\mathcal  X$, we have $\alpha_h>0$ for any $h>0$ such that $\mathcal{X}\not\subset \mathcal{V}_h$.

\begin{theo}\label{th:3phases} Assume \eqref{ass:1} and \eqref{ass:2}.
\begin{itemize}
    \item[(i)] Assume furthermore \eqref{ass:3}. Then, there exists $C>0$ such that for any $T\geq 3$,
    \begin{equation}
    \mathbb{P}\left(\sup_{t\in[3,T]}\left(\mathcal{E}\left(\nu_{t}^K\right) \frac{t}{C\log(t)}\right)\le1\right)\underset{K\rightarrow+\infty}{\longrightarrow}1.\end{equation}
    \item[(ii)] Let $h>0$ such that $\mathcal{X}\not\subset \mathcal{V}_h$. 
    \[\inf_{\nu_0^K\in \mathcal{B}_{\eta(h)/2}\cap\mathcal{M}^K}\mathbb{P}_{\nu_0^K}\left(\left\{\mathrm{supp}(\nu_{r(h)\log K}^K)\subset\mathcal{V}_h\right\}\cap\left\{\sup_{t\in\left[0,r(h)\log K\right]}\mathcal{E}\left(\nu_t^K\right)\le\eta(h) \right\}\right)\underset{K\rightarrow+\infty}{\longrightarrow}1,\]
    where  recalling that $\alpha_h$ is defined in \eqref{def:alpha_h},
    $$r(h):=\frac{3}{\alpha_h}, \qquad \eta(h)=\frac{1}{8\|c\|_\infty}\alpha_h^2.$$
    \item[(iii)] For $\varepsilon>0$ small enough, there exists $h=h(\varepsilon)>0$ and $C=C(\varepsilon)>0$, such that:
    \[\inf_{\underset{\mathrm{supp}(\nu_0^K)\subset\mathcal{V}_h}{\nu_0^K\in \mathcal{B}_{\varepsilon/2}\cap\mathcal{M}^K}}\mathbb{P}_{\nu_0^K}\left(\sup_{t\in\left[0,e^{C(\varepsilon) K}\right]}\mathcal{E}\left(\nu_t^K\right)\le\varepsilon\right)\underset{{K\rightarrow+\infty}}{\longrightarrow}1.\]
    Moreover,  $h(\varepsilon)$  can be chosen as $\beta \varepsilon$ for $\beta$ small enough, and $C(\varepsilon)$ as a quadratic function of $\varepsilon$ in the neighbourhood of $0$. 
\end{itemize}

\end{theo}
We  prove these results in the following sections. More precisely, $(i)$ is given by Proposition \ref{prop:phase1}, $(ii)$ is a consequence of forthcoming Proposition \ref{prop:extinct} and $(iii)$ is a direct consequence of Proposition \ref{prop:tempsexp}.
\begin{cor}\label{cor:mainresult}
Assume \eqref{ass:1}, \eqref{ass:2} and \eqref{ass:3}. Then there exists $C>0$ such that for $\varepsilon>0$ small enough we have:
\begin{equation}\label{eq:resultE}
    \lim_{K\rightarrow+\infty}\mathbb{P}\left(\sup_{t\in\left[\varepsilon^{-2},e^{\varepsilon ^2 K/C}\right]}\mathcal{E}\left(\nu_t^K\right)\le\varepsilon\right)
=1.
\end{equation}
In particular for all $\delta>0$ there is some $C>0$ such that:
\begin{equation}\label{eq:resultBL}
    \lim_{K\rightarrow+\infty}\mathbb P\left(\sup_{t\in [C, e^{K/C}]}\|\nu_t^K-\bar \xi\|_{\mathrm{BL}}\leq \delta\right)=1.
\end{equation}
Moreover if $\eqref{ass:1b}$ holds, then there is some constant $C>0$ such that for all $\delta>0$ small enough:
\begin{equation}\label{eq:resultBLquantifié}
    \lim_{K\rightarrow+\infty}\mathbb{P}\left(\sup_{t\in\left[\varepsilon(\delta)^{-2},e^{\varepsilon(\delta)^2 K/C}\right]}\|\nu_t^K-\bar \xi\|_{\mathrm{BL}}\leq \delta\right).
=1\quad\text{where }\varepsilon(\delta)=e^{-C/\delta^2}
\end{equation}
\end{cor}
This Corollary is proved in Section \ref{subsec:proofofmainresult}. 

\subsection{Phase 1: Approximation on finite time horizon}\label{subsec:phase1}

The stochastic process $(\nu_t^K)_{t\ge0}$ introduced in Section~\ref{subsec:stocproc} is a density-dependent Markov process, which can be seen as a particular case of the models considered in \cite{Fournier_2004}. In that article, Fournier and M\'el\'eard prove, for  $K\rightarrow+\infty$, the convergence of the process $(\nu_t^K)_{t\in [0,T]}$ for the Skorokhod topology in $\mathbb{D}([0,T],M(\mathcal{X}))$ to a deterministic continuous measure-valued process $(\xi_t)_{t\in [0,T]}$, solution of an integro-differential system. Their result is proved  under some moment assumptions on the initial condition that we relax  below.
\begin{lem}\label{lem:ConvIntegroDiff} 
Assume \eqref{ass:1}, \eqref{ass:2}, and (\ref{ass:3}.$i$).\\
Then for all $T>0$, the sequence $(\nu^K)_K$ converges in law as $K$ tends to infinity,  to $\xi$ in  $C([0,T],M(\mathcal{X}))$, for  the Skorokhod topology $\mathbb{D}([0,T],M(\mathcal{X}))$. This  limit $\xi$ is the unique solution of the following equation written in its weak form: 

$$\langle\xi_t,\phi\rangle=\langle\xi_0,\phi\rangle+\int_0^t\int_{\mathcal X} \phi(x)(a(x)-c[\xi_s](x))\xi_s(\mathrm{d}x) \mathrm{d}s,$$
for all $t\in [0,T]$ and $\phi$ bounded and measurable function  from $\mathcal{X}$ to $\mathbb{R}$.
\end{lem}
\begin{proof} We first assume that the initial condition enjoys a bounded  third moment :
 $$\sup_K\mathbb{E}\left[\langle\nu_0^K,1\rangle^3\right]<+\infty.$$
We can then apply  Theorem 5.3 \cite{Fournier_2004} under Assumptions \eqref{ass:1}, \eqref{ass:2}, and (\ref{ass:3}.$i$). \\
Let us now check that we can get rid of the third moment assumption by a truncation argument of the initial condition. We consider  the initial empirical measure restricted to the first $KA$ individuals, where $A>\langle\xi_0,1\rangle$ is fixed.
$$\nu_0^{A,K}=\frac{1}{K}\sum_{i=1}^{N_0^K\wedge (KA)}\delta_{X_0^{K,i}}.$$
Using the continuity of $(\nu\mapsto\langle \nu,1\rangle)$ from $M(\mathcal{X})$ to $\mathbb{R}_+$ and (\ref{ass:3}.$i$), we get that $\langle\nu_0^K,1\rangle$
converges in law to $ \langle\xi_0,1\rangle$ as $K\rightarrow \infty$. 
In particular, $$\mathbb{P}\left(N_0^K>KA\right)\underset{K\rightarrow+\infty}{\longrightarrow}0, \qquad
\mathbb{P}\left(\nu_0^{A,K}=\nu_0^K\right)\underset{K\rightarrow+\infty}{\longrightarrow}1.$$
Recalling that $\nu_0^K$ converges in law to $\xi_0$, this shows that $\nu_0^{A,K}$ converges in law to $\xi_0$ as $K\rightarrow\infty$.
Now, we consider $(\nu_t^{A,K})_{t\ge0}$ the process started from initial value  $\nu_0^{A,K}$. It is the unique strong  solution of :
\begin{align*}
    \nu_t^{A,K}=\nu_0^{A,K}&+\frac{1}{K}\left(\int_0^t\int_{\mathbb{N}^*}\int_0^\infty \delta_{Y_{s^-}^{A,K,i}}\mathds{1}_{\left\{i\leq N_{s^-}^{A,K},\;\theta\leq b\left(Y_{s^-}^{A,K,i}\right)\right\}}N_1(\mathrm{d}s,\mathrm{d}i,\mathrm{d}\theta)\right)\\
    &- \frac{1}{K}\left(\int_0^t\int_{\mathbb{N}^*}\int_0^\infty \delta_{Y_{s^-}^{A,K,i}}\mathds{1}_{\left\{i\leq N_{s^-}^{A,K},\;\theta\leq d\left(Y_{s^-}^{A,K,i}\right)+c\left[\nu_{s^-}^{A,K}\right]\left(Y_{s^-}^{A,K,i}\right)\right\}}N_2(\mathrm{d}s,\mathrm{d}i,\mathrm{d}\theta)\right),
\end{align*}
where $Y_t^{A,K,i}:=x_i(\nu_t^{A,K})$ and $N_t^{A,K}=K\nu_t^{A,K}(\mathcal X)$, as in the introduction.\\
Since $\langle \nu_0^{A,K},1\rangle\le A<+\infty$ a.s., we can apply the result proved above under third-moment assumption.  We  get that $(\nu_t^{A,K})_{t\ge0}$ converges weakly to $(\xi_t)_{t\ge0}$ in $\mathbb{D}([0,T],M(\mathcal{X}))$ when $K{\rightarrow}+\infty$.
Observing that pathwise uniqueness ensures that 
$$\{\nu_0^{A,K}=\nu_0^K\}\subset
\left\{(\nu_t^{A,K})_{t\in[0,T]}=(\nu_t^K)_{t\in[0,T]}\right\},$$ 
which concludes.
\end{proof}
The resulting integro-differential equation describes a population structured by a continuous phenotypic trait $x\in\mathcal X$, subject to a local birth term and a non-local competition term. 
Using the fact that $\xi$ is continuous in time, we obtain that the  convergence in law for Skorokhod topology of the last statement holds  uniformly  in time, see   e.g. \cite{Billingsleybook99}, Section~12. Adding that  $d_{\mathrm{BL}}$ controls the narrow convergence in $M(\mathcal{X})$, we get the following result.
\begin{cor}\label{rem:SupW}
Assume \eqref{ass:1} and (\ref{ass:3}.$i$). For all $T>0$ and $\delta>0$,
$$\mathbb{P}\left(\sup_{t\in[0,T]}\|\nu_t^K-\xi_t\|_{\mathrm{BL}}\ge\delta\right)\underset{K\rightarrow+\infty}{\longrightarrow}0.$$
\end{cor}

Using the 
convergence of $\xi_t$ towards the ESD $\bar \xi$  established in \cite{jabin:hal-00602077} using the energy, we derive the  following estimate for the sequence of stochastic processes.
\begin{prop}\label{prop:phase1}
Assume \eqref{ass:1} and \eqref{ass:3}. Then there is $C>0$ such that for any $T\geq 3$, 
    \begin{equation}
     \mathbb{P}\left(\sup_{t\in[3,T]}\left(\mathcal{E}\left(\nu_{t}^K\right) \frac{t}{C\log(t)}\right)\le1\right)\underset{K\rightarrow+\infty}{\longrightarrow}1.\end{equation}
\end{prop}
\begin{proof}[Proof of Proposition~\ref{prop:phase1}]
From assumption (\ref{ass:1}.$iii$), we observe:
$$\frac{\mathrm d}{\mathrm dt}\xi_t(\mathcal X)=\int_\mathcal X (a-c[\xi_t])\mathrm d\xi_t\le \|a\|_{L^\infty}\xi_t(\mathcal X)-\underline c\,\xi_t(\mathcal X)^2.$$
We obtain that $\xi_t(\mathcal{X})\le y_t$ for any $t\ge0$, where $(y_t)_{t\geq 0}$ is the solution of the logistic equation $y'=y(\|a\|_{L^\infty}-\underline{c}y)$ with $y_0=\xi_0(\mathcal X)$. This ensures that for any  $t\ge0$, we have $$\xi_t(\mathcal{X})\le m-1, \quad \text{where } \,  m:= \max\left(\xi_0(\mathcal X),\frac{\|a\|_{L^\infty}}{\underline{c}}\right)+1.$$
Furthermore, by definition of $\|.\|_{\mathrm{BL}}$, 
 $|\nu_t^K(\mathcal{X})-\xi_t(\mathcal{X})|\le\|\nu_t^K-\xi_t\|_{\mathrm{BL}}$. By Corollary \ref{rem:SupW}, we know that this latter converges to zero on finite time interval as $K\rightarrow \infty$. So we get
$$\mathbb{P}\left(\sup_{t\in[0,T]}\nu_t^K(\mathcal{X})\le m\right)\underset{K\rightarrow+\infty}{\longrightarrow}1.$$
Using \cite{jabin:hal-00602077}, under Assumptions \eqref{ass:1}, (\ref{ass:3}.$ii$,$iii$), and \eqref{hyp:X}, there exists $C\geq 0$ such that for any $t\geq 3$, $$\mathcal{E}\left(\xi_t\right)\le C\frac{\log t}{t}.$$
Fix $T\geq 3$. By Lipschitz-continuity of $\mathcal{E}$ on $M_m(\mathcal{X})$ (Lemma \ref{lem:lipschitz}), there exists  $\delta>0$ such that:
$$\forall \mu,\nu\in M_m(\mathcal{X}),\quad\|\mu-\nu\|_{\mathrm{BL}}\le\delta\Rightarrow\left|\mathcal{E}(\mu)-\mathcal{E}(\nu)\right|\le {C}\frac{\log T}{T}.$$
We deduce from the last two inequalities and by the triangle inequality, that for all $t\in[3,T]$:
$$\left\{\|\nu_t^K-\xi_t\|_{\mathrm{BL}}\le\delta\right\}\cap\{\nu_t^K(\mathcal{X})\le m\}\subset \left\{\mathcal{E}\left(\nu_t^K\right)\le  \frac{C\log(t)}{t}+\frac{C\log(T)}{T}\le \frac{2C\log(t)}{t}\right\}.
 $$
 Taking intersections, we obtain:
 $$\left\{\sup_{t\in[3,T]}\|\nu_t^K-\xi_t\|_{\mathrm{BL}}\le\delta\right\}\cap\left\{\sup_{t\in[3,T]}\nu_t^K(\mathcal{X})\le m\right\}\subset \left\{\sup_{t\in[3,T]}\left(\mathcal{E}\left(\nu_t^K\right)\frac{t}{2C\log(t)}\right)\le 1\right\}.
 $$
We conclude using  again Corollary \ref{rem:SupW}, so that the probability of the left hand side converges to to $1$.
\end{proof}
Proposition~\ref{prop:phase1} proves Theorem \ref{th:3phases}-(i).

\subsection{Phase 2: Concentration of traits on $\log K$ scale}
\label{concentration}
Recall equation (\ref{eq:evolE0}):
\begin{equation}\label{eq:evolE0_2}
\mathcal{E}(\nu_t^K)=\mathcal{E}(\nu_0^K)-\int_0^t \left(D(\nu_s^K)-\frac{1}{K}R(\nu_s^K)\right)\mathrm{d}s+M_t^K.
\end{equation}
The term $D$ explains the tendency of $\mathcal{E}$ to decrease. We would like to control from below its value, but lower-bounding $D$ is actually a subtle task. Indeed, observe that $D(\xi)=0$ if and only if $\xi$ is a stationary point of (\ref{eq:EDP}). The main difficulty in obtaining a lower bound on $D$ is that there exists an infinite number of possible stationary points for this PDE. As an example, for any choice of $x\in\mathcal{X}$ such that $a(x)>0$, we have a different stationary measure, which is the monomorphic population $\frac{a(x)}{c(x,x)}\delta_x$.

\subsubsection{A first result of metastability}\label{subsec:souslineaire}
For now, we do not seek a sharp lower
bound for $D$. We first show  that using $D\ge0$ already provides sublinear time scales for metastability. To do this, we use classical  exponential martingale inequalities. Together with comparison with subcritical branching process,  it will suffice to prove the extinction of maladapted traits on $\log K$ scale.

For all $\theta>0$, we define: $$T^K(\theta):=\inf\{t\ge0\;|\;\nu^K_t\notin \mathcal{B}_\theta\}=\inf\{t\ge0\;|\;\mathcal{E}(\nu^K_t)> \theta\},$$ be the first time at which $\nu^K$ escapes the $\theta$-neighbourhood of the equilibrium.

In this subsection, we do not need to assume that the equilibrium $\bar \xi$ is a sum of Dirac masses.

To derive a lower-bound on $T^K(\varepsilon)$, we use equation \eqref{eq:evolE0_2} for $t\in[0,T^K(\varepsilon)]$. Let us make the following simple observation: for any $\nu\in M(\mathcal{X})$,
\begin{equation}\label{MasseLeqc}
    \nu(\mathcal{X})\le \frac{1}{\sqrt{\underline{c}}}\|\nu\|_c, \quad \text{where } \, \underline{c}:=\inf_{\mathcal X^2} c\in (0,\infty).
\end{equation}
It comes by definition of $\|\nu\|_c^2$ and the positivity of all quantities. Since we have $\|\nu-\bar\xi\|_c\le\sqrt{2\mathcal{E}(\nu)}$ by \eqref{eq:Egeqc}, it comes by the triangle inequality:
\[\nu(\mathcal{X})\le\frac{1}{\sqrt{\underline{c}}}\left(\|\bar\xi\|_c+\sqrt{2\mathcal{E}(\nu)}\right).\]
Thus:
\begin{equation}\label{B_in_Mm}
    \forall\varepsilon>0,\exists m>0,\quad\mathcal{B}_\varepsilon\subset M_m(\mathcal{X}).
\end{equation}
Then by the last point of Proposition \ref{prop:decompsemimart}, we get that $(M_{t\wedge T^K(\varepsilon)}^K)_t$ is a martingale. Moreover $R$ is locally bounded on $M(\mathcal X)$, so we have:
\begin{equation}\label{Rlocallybounded}
    \forall\varepsilon>0,\exists C>0,\forall\nu\in\mathcal{B}_\varepsilon,\quad|R(\nu)|\le C.
\end{equation}
Let $\varepsilon>0$. Consider now $m>0$ such that $\mathcal{B}_\varepsilon\subset M_m(\mathcal{X})$, and $C>0$ such that: $\forall \nu\in\mathcal{B}_\varepsilon,\;|R(\nu)|\le C$.
By \eqref{eq:evolE0} and $D\ge0$, we thus get:
\begin{equation}\label{eq:decrdegenE}
\forall t\in[0,T^K(\varepsilon)],\qquad \mathcal{E}(\nu_t^K)\le \mathcal{E}(\nu_0^K)+\frac{C}{K}t+M_t^K.
\end{equation}
We seek to estimate the time required for $\mathcal{E}(\nu_t^K)$ to become larger than $\varepsilon$, when starting for instance from $\mathcal{E}(\nu_0^K)\le \varepsilon/2$. In time scale negligible compared to $K$, term $t/K$ vanishes. It remains to control $M_t^K$  on this time scale. For this, we use below a classical and general exponential inequality for martingales.
\begin{restatable}{lem}{MartPois}\label{theo:mart-poiss}
    Let $X$ be a metric space and $N$ a Poisson point measure with intensity $\mathrm{d}t\;\mu(\mathrm{d}x)$ on $\mathbb{R}_+\times X$, where $\mu$ is a finite measure on a metric space $X$. Denote by $\tilde{N}$ the compensated Poisson point measure, that is $\tilde{N}(\mathrm{d}s,\mathrm{d}x)=N(\mathrm{d}s,\mathrm{d}x)-\mathrm{d}s\times\mu(\mathrm{d}x)$. Let $H$ be bounded  predictable map  from $\mathbb{R}_+\times X$ to $\mathbb R$ and  define for any $t\geq 0$,
    $$M_t=\int_0^t\int_XH_s(x)\tilde{N}(\mathrm{d}s,\mathrm{d}x).$$
    Then $M$ is a well-defined martingale and for all
    $\alpha>0$ and $\lambda>0$ and $t>0$,
    \begin{equation}\label{eq:expin}
        \mathbb{P}\left(\sup_{0\leq s\leq t}|M_s|\ge\alpha\right)\leq 2\exp\left(t\, \mu(X)\, \tau\left(\lambda\| H\|_\infty\right)-\lambda\alpha\right),
    \end{equation}
    where $\tau(x)=e^x-1-x$.
\end{restatable}
We omit the proof. By the boundedness and predictability of \(H\), \(M\) is a martingale; see \cite[Chapter~II, Section~3]{Ikeda-Watanabe}. The standard exponential martingale inequality for Poisson stochastic integrals then gives \eqref{eq:expin}.

This allows us to obtain the following estimate:
\begin{prop}\label{prop:martsublinear}Assume \eqref{ass:1} and let $\varepsilon>0$.

For any fixed
$\alpha>0$, there exists $C>0$ such that for any $\gamma\in(0,1)$, if $K$ is sufficiently large, then we have:
$$\sup_{\nu_0^K\in \mathcal{B}_{\varepsilon}}\mathbb{P}\left(\sup_{0\le s\le K^\gamma\wedge T^K(\varepsilon)}|M_s^K|\ge \alpha\right)\le C\exp\left(-\alpha K^{\frac{1-\gamma}{2}}\right).$$
\end{prop}
\begin{proof}
We recall from Proposition \ref{prop:evolE0} that the martingale $M^K$ can be written as
\begin{align*}
M_t^K&=\sum_{1\leq j,k\leq 2}\int_0^t\int_\mathbb{N}\int_0^\infty
H_{i,\theta}^{(j,k)}(\nu_{s-}^K) \tilde N_j(\mathrm{d}s,\mathrm{d}i,\mathrm{d}\theta).
\end{align*}
We prove the desired estimate for each component of $M^K$, and can conclude by the triangle inequality.  Actually, the proofs are similar, and we just detail the estimate for 
$$Y_t^{K}=\int_0^t\int_\mathbb{N}\int_0^\infty
H_{i,\theta}^{(2,1)}(\nu_{s-}^K) \tilde N_2(\mathrm{d}s,\mathrm{d}i,\mathrm{d}\theta),$$
where
$$H_{i,\theta}^{(2,1)}(\nu)=\frac{1}{K}\left(a(x_i)-c[\nu](x_i)\right)\mathds{1}_{\left\{i\leq n,\;\theta\leq d\left(x_i\right)+c\left[\nu\right]\left(x_i\right)\right\}}.$$
Thus $(H_{i,\theta}^{(2,1)}(\nu_{s-}^K))_s$ is predictable, and 
bounded for $s\le T^K(\varepsilon)$ by $C_0/K$, where $C_0=\|a\|_{L^\infty}+\|c\|_{L^\infty} (m+1)$ and $m$ chosen such that $\mathcal{B}_\varepsilon\subset M_m(\mathcal X)$.
The intensity $q$ of $N_2$ satisfies $q(\mathrm{d}s,\mathrm{d}i,\mathrm{d}\theta)=\mathrm{d}s\times\mu(\mathrm{d}i,\mathrm{d}\theta)$ with $\mu(\mathrm{d}i,\mathrm{d}\theta)=\sum_{k=0}^\infty\delta_k(\mathrm{d}i)\times\mathrm{d}\theta$. 
Thus $X:=\{1,\dots,Km\}\times[0, \|b\|_{L^\infty}+ \|d\|_{L^\infty}+\|c\|_{L^\infty} m]$ satisfies $\mu(X)\le K\tilde \mu$ with $\tilde\mu=m(\|b\|_{L^\infty}+\|d\|_{L^\infty}+\|c\|_{L^\infty} m)$.

We can then apply Lemma \ref{theo:mart-poiss} to the following martingale $\tilde Y^K$:
\[\tilde Y_t^K=\int_0^t\int_\mathbb{N}\int_0^\infty
\left(H_{i,\theta}^{(2,1)}(\nu_{s-}^K)\wedge \frac{C_0}{K}\right)\vee\left(-\frac{C_0}{K}\right) \mathds{1}_{\langle\nu_{s^-}^K,1\rangle\le m}\tilde N_2(\mathrm{d}s,\mathrm{d}i,\mathrm{d}\theta),\]
which gives for all $\alpha>0,\lambda>0, t>0$, 
$$\mathbb{P}\left(\sup_{0\leq s\leq t\wedge T^K(\varepsilon)}|\tilde Y_s^{K}|\ge\frac{\alpha}{4}\right)\leq 2\left(t\tilde{\mu}K\tau\left(\lambda C_0/K\right)-\lambda\frac{\alpha}{4}\right).$$

We observe that $Y_{s\wedge T^K(\varepsilon)}=\tilde Y_{s\wedge T^K(\varepsilon)}$ for all $s\ge0$, thus taking $t=K^\gamma$ and $\lambda=4K^{\frac{1-\gamma}{2}}$ yields
$$\mathbb{P}\left(\sup_{0\leq s\leq K^\gamma\wedge T^K(\varepsilon)}|Y_s^{K}|\ge\frac{\alpha}{4}\right)\leq 2\exp\left(\tilde{\mu}K^{1+\gamma}\tau\left(4C_0K^{-\frac{1+\gamma}{2}}\right)-K^{\frac{1-\gamma}{2}}\alpha\right).$$
Using that $\tau(x)=e^x-1-x\underset{x\rightarrow0}{\sim}{x^2}/{2}$ yields the expected bound and conclusion.
\end{proof}
This proposition leads to the following weak result, which gives control on the probability that exit time $T^K(\varepsilon)=\inf\{t\ge0\;|\;\nu_t^K\notin \mathcal{B}_\varepsilon\}$ is observed in time scale $K^\gamma$:
\begin{prop}\label{prop:echellesouslin}Assume \eqref{ass:1}. Let $\varepsilon>0$. There 
is $C>0$ such that for any $\gamma \in(0,1)$, if $K$ is sufficiently large then:
$$\sup_{\nu_0^K\in \mathcal{B}_{\varepsilon/2}}\mathbb{P}\left(T^K(\varepsilon)\le K^\gamma\right)\le C\exp\left(-\frac{\varepsilon}{4} K^{\frac{1-\gamma}{2}}\right).$$
\begin{proof}
Fix some $\gamma\in(0,1)$, and $\nu_0^K\in \mathcal{B}_{\varepsilon/2}$. By \eqref{eq:decrdegenE}, for $K$ sufficiently large, and any  $t\in[0,K^\gamma\wedge T^K(\varepsilon)]$, 
$$\mathcal{E}(\nu_t^K)\le \mathcal{E}(\nu_0^K)+\frac{\varepsilon}{4}+M_t^K\le\frac{3}{4}\varepsilon+M_t^K.$$
Then 
$\{T^K(\varepsilon)\le K^\gamma\} \subset \{\sup_{0\le s\le K^\gamma\wedge T^K(\varepsilon)}|M_s^K|\ge \varepsilon/4\}$ and
 by Proposition \ref{prop:martsublinear}:
$$\sup_{\nu_0^K\in \mathcal{B}_{\varepsilon/2}}\mathbb{P}\left(T^K(\varepsilon)\le K^\gamma\right)\le \sup_{\nu_0^K\in \mathcal{B}_\varepsilon}\mathbb{P}\left(\sup_{0\le s\le K^\gamma\wedge T^K(\varepsilon)}|M_s^K|\ge\frac{\varepsilon}{4}\right)\le C \exp \left(-\frac{\varepsilon}{4} K^{\frac{1-\gamma}{2}}\right),$$
for $K$ large enough (depending on $\gamma$, but $C$ does not depend on $\gamma$). This ends the proof.
\end{proof}

\end{prop}

\subsubsection{Concentration of the support to  optimal traits}\label{subsec:concentration}

We introduce  the set of traits whose associated growth rate at equilibrium is below $-\alpha$: $$\mathcal{X}_\alpha:=\{x\in\mathcal{X}\;|\;a(x)-c[\bar \xi](x)\le-\alpha\},$$
for $\alpha>0$. When $\nu_t^K$ is close to $\bar\xi$, we  expect individuals in $\mathcal{X}_\alpha$ behaving like subcritical branching processes. Using  Assumption \eqref{ass:2} and  $\mathcal{X}$ compact, we see that the complement of any neighbourhood of $\mathrm{supp}(\bar\xi)=\{\bar x_1,\dots,\bar x_n\}$ is contained in some $\mathcal{X}_\alpha$. This is why the support of $\nu_t^K$ will shrink to a neighbourhood of $\mathrm{supp}(\bar\xi)$.
We show that this comparison with subcritical branching processes holds. The subtlety is that we need to ensure that $\nu_t^K$ stays close to $\bar \xi$ during all the period of extinction in $\mathcal{X}_\alpha$.\\

It is well known that a subcritical branching process with initial population of size $K$ will become extinct in a time scale of order $\log K$. This can be captured by first moment estimate for instance. Furthermore,   in the last subsection, we proved that $\nu_t^K$ can stay in the neighbourhood of $\bar \xi$ during sublinear scales, which is enough to observe extinction on the $\log K$ time scale.
The following theorem states that with high probability  individuals whose traits are outside a neighbourhood of traits of the equilibrium $\mathrm{supp}(\bar\xi)$  become extinct before the measure $\nu_t^K$ has left the neighbourhood $\mathcal{B}_\varepsilon$ of $\bar \xi$.

\begin{prop}\label{prop:extinct} Assume \eqref{ass:1} and let $\alpha>0$, and $\eta=\frac{1}{8\|c\|_\infty}\alpha^2$. Then for all $r >{2}/{\alpha}$, 
$$\forall \alpha>0,\quad \lim_{K\rightarrow+\infty}\inf_{\nu_0^K\in \mathcal{B}_{\eta/2}\cap\mathcal{M}^K}\mathbb{P}_{\nu_0^K}\left(\left\{\mathrm{supp}(\nu_{r\log K}^K)\subset\mathcal{X}\setminus\mathcal{X}_\alpha\right\}\cap\left\{T^K(\eta)> r\log K\right\}\right)=1.$$
\end{prop}
\begin{proof}
Let $\alpha>0$. Using that
\[c[\nu-\bar\xi|(x)=\langle \nu-\bar\xi,\delta_x\rangle_c.\]
We get by Cauchy-Schwarz inequality:
\begin{equation}\label{eq:chatGPT}
    |c[\nu-\bar\xi|(x)|\le\|\nu-\bar\xi\|_c\|\delta_x\|_c=\sqrt{c(x,x)}\|\nu-\bar\xi\|_c.
\end{equation}
Thus we get:
\[\|c[\nu-\bar\xi]\|_\infty\le\sqrt{\|c\|_\infty}\sqrt{2\mathcal{E}(\nu)}.\]
Let $\eta=\frac{1}{8\|c\|_\infty}\alpha^2$. Thus we have $\nu\in B_\eta\implies \|c[\nu-\bar\xi]\|_\infty\le\frac{\alpha}{2}$. As a consequence, for any
$t< T^K(\eta)$, and for any $x\in \mathcal X_{\alpha}$, we get
\begin{align}
\label{majtxcroiss}
    d(x)+c[\nu_t^K](x)&\geq b(x)-\sup_{\mathcal X_{\alpha}} \left(a-c[\bar \xi]\right)-\left\|c[\nu-\bar\xi]\right\|_{L^\infty(\mathcal{X})} \geq b(x) +\frac{\alpha}{2}.
    \end{align}
We can then dominate $(K\nu_t^K(\{x\})_{t\ge0}$ by a subcritical birth-and-death process $(Z_t^x)_{t\ge0}$, with birth rate $b(x)$ and death rate $b(x)+\frac{\alpha}{2}$ up to $T^K(\eta)$. More precisely, one can define for each $x\in\mathrm{supp}(\nu_0^K)\cap\mathcal{X}_\alpha$, a process $(Z_t^x)_{t\ge0}$, such that the following properties hold:
$$\left\{\begin{array}{lll}
&Z_0^x=K\nu_0^K(\{x\})\\
&\forall t< T^K(\eta), Z_t^x\ge K\nu_t^K(\{x\})\\
&(Z_t^x)_{t\ge0}\text{ is a birth-and-death process with birth rate } b(x)\text{ and death rate }b(x)+\frac{\alpha}{2}
\end{array}\right.$$
Now define for all $t\ge0$:
$$\mu_t^K=\sum_{x\in\mathrm{supp}(\nu_0^K)\cap\mathcal{X}_\alpha}Z_t^x\delta_x.$$
For all $x\in\mathrm{supp}(\nu_0^K)\cap\mathcal{X}_\alpha$, we know that $\mathbb{P}(Z_t^x>0)\le Z_0^xe^{-\frac{\alpha}{2}t}$, since $(Z_t^x)_{t\ge0}$ is a pure birth-and-death process with net growth rate $-\alpha/2$. So it comes:
\[\mathbb{P}(\langle\mu_t^K,1\rangle>0)\le\sum_{x\in\mathrm{supp}(\nu_0^K)\cap\mathcal{X}_\alpha}Z_0^xe^{-\frac{\alpha}{2}t}=K\nu_0^K(\mathcal{X}_\alpha)e^{-\frac{\alpha}{2}t}.\]
Now choose $r>2/\alpha$ and take $t=r\log K$. We obtain:
\begin{align*}
    \mathbb{P}(\nu_t^K(\mathcal{X}_\alpha)>0)&\le\mathbb{P}(T^K(\eta)\le t)+\mathbb{P}(\{\nu_t^K(\mathcal{X}_\alpha)>0\}\cap\{T^K(\eta)> t\})\\
    &\le \mathbb{P}(T^K(\eta)\le t)+\mathbb{P}(\langle\mu_t^K,1\rangle>0)\le \mathbb{P}(T^K(\eta)\le t)+\nu_0^K(\mathcal{X}_\alpha)K^{1-r\frac{\alpha}{2}}.
\end{align*}
Consider now $m>0$ such that $\mathcal{B}_\eta=\{\mu\in M(\mathcal{X})\;|\;\mathcal{E}(\mu)\le\eta\}\subset M_m(\mathcal{X})$. The second term in the last inequality is thus bounded by $mK^{1-r\frac{\alpha}{2}}$. In addition, using Proposition \ref{prop:echellesouslin} (with $\gamma=1/2$ for instance) we can also bound the first term, and thus we finally get:
\[\sup_{\nu_0^K\in\mathcal{B}_{\eta/2}\cap\mathcal{M}^K}\mathbb{P}_{\nu_0^K}(\nu_{r\log K}^K(\mathcal{X}_\alpha)>0)\underset{K\rightarrow+\infty}{\longrightarrow}0,\]
which concludes, using again the uniform bound on $\mathbb{P}(T^K(\eta)<r\log K)$ given by Proposition \ref{prop:echellesouslin}.

\end{proof}

Recall the definition of $\mathcal{V}_h$ the $h$-neighbourhood of $\mathrm{supp}(\bar\xi)$:
$$\mathcal{V}_h:=\bigcup_{i=1}^n B_h(\bar x_i),$$
From the last result and with assumption \eqref{ass:2}, we can derive the point $(ii)$ of Theorem \ref{th:3phases}.
\begin{proof}[Proof of Theorem \ref{th:3phases}-$(ii)$.]
Recall from Assumption (\ref{ass:2}.$ii$) that 
for any  $x\in\mathcal{X}\setminus\mathrm{supp}(\bar\xi),\;a(x)-c[\bar\xi](x)<0$. Let $h>0$ and recall from \eqref{def:Vh} that    $\mathcal{V}_h=\bigcup_{i=1}^n B_h(\bar x_i)$. The real number
\[
\alpha_h:=-\sup_{\mathcal{X}\setminus\mathcal{V}_h}(a-c[\bar\xi])\]

is positive by continuity of $a$ and $c[\bar\xi]$, compactness of $\mathcal{X}$ and definition of $\mathcal{V}_h$.
We can then apply Proposition \ref{prop:extinct} for $r(h)>\frac{2}{\alpha_h}$, which gives the result.\\

\end{proof}

\subsection{Phase 3: Stability on exponential time scale}\label{subsec:phase3}

In the previous section we proved that with high probability and in a time scale of order $\log K$, $\nu_t^K$ becomes supported in $\mathcal{V}_h$ without having escaped from $\mathcal{B}_\varepsilon$. Since individuals are now confined in $\mathcal{V}_h$, we expect the process to be close to a finite  dimensional Lotka--Volterra system. Indeed  for $h$ small enough, the birth and death rates are almost constant on the balls $B_h(\bar x_i)$ and the number of balls is finite. Thanks to this comparison with finite-dimensional setting, we will prove that the process remains close to its equilibrium during exponential time scale, as usually in Freidlin--Wentzell theory,  for finite-dimensional Markov processes.

We first recall some results for the finite-dimensional case, and give some extensions with our framework (using energy $\mathcal{E}$, which is less standard). Then we show how to make a bridge between the finite-dimensional case and the process $\nu_t^K$ for $\mathrm{supp}(\nu_0^K)\subset\mathcal{V}_h$.

\subsubsection{The finite-dimensional case}
In this subsection we study the case where the initial support consists of finitely many prescribed traits. We assume 
$$\mathrm{supp}(\nu_0^K)=\mathrm{supp}(\bar\xi)=\{\bar x_1,\dots \bar x_n\}.$$ Then $(\nu_t^K)_{t\ge0}$ is a density-dependent Markov chain taking value in an $n-$ dimensional space. Classic results (see e.g. \cite{EthierKurtz2005}) ensure that when $K$ tends to $+\infty$, the process $((\nu_t^K(\{\bar x_i\}))_{1\le i\le n})_{t\ge0}$ converges on finite time horizons to the Lotka--Volterra system (provided that $(\nu_0^K(\{\bar x_i\}))_{1\le i\le n}$ converges):
\begin{equation}\label{eq:LotVolDimFin}
\forall i\in\{1,\dots,n\},\;u_i'(t)=u_i(t)\left(a(\bar x_i)-\sum_{j=1}^n c(\bar x_i,\bar x_j)u_j(t)\right).
\end{equation}
Let us define $$r=(a(\bar x_i))_{1\le i\le n}\in\mathbb{R}^n, \qquad  B=(c(\bar x_i,\bar x_j))_{1\le i,j\le n}.$$
Then $B$ is a symmetric positive-definite matrix and $\bar u=(\bar\xi(\{\bar x_i\}))_{1\le i\le n}\in(\mathbb{R}_+^*)^n$ satisfies: $r=B\bar u$.

It is well known (see e.g. \cite{Hofbauer1998}) that in this case $\bar u$ is a global attractor (on the strictly positive orthant) of (\ref{eq:LotVolDimFin}) and is exponentially stable. In this context, the Freidlin--Wentzell theory, adapted for perturbation by compensated Poisson process, can be invoked (see, e.g., \cite{kratz:hal-01272004}, for an epidemic model). The fact that exit time from equilibrium  happens  at exponential  scale, i.e. $T^K(\varepsilon)\ge \exp(C_\varepsilon K)$ with high probability, is then expected. Freidlin--Wentzell theory also provides an expression for the good constant $C_\varepsilon>0$. In our context, we will prove that $C_\varepsilon$ is indeed positive. We do not focus in this work on the  characterisation of the precise exit time.

From now, we restrict the study to measures whose support are $\{\bar x_1,\dots,\bar x_n\}$, so we will identify vectors in $\mathbb{R}_+^n$ and sum of Dirac masses on $\{\bar x_1,\dots,\bar x_n\}$. In particular, the energy $\mathcal E$ writes now simply

$$\mathcal{E}(u)=\mathcal{E}\left(\sum_{i=1}^n u_i\delta_{\bar x_i}\right)=\frac{1}{2}\|\sqrt{B}(u-\bar{u})\|_2^2,$$
for  $u\in \mathbb{R}_+^n$, where $\|.\|_2$ is the Euclidean norm on $\mathbb{R}^n$. Indeed
 $c[\bar\xi](\bar x_i)-a(\bar x_i)=0$ for every $i$ and second component of definition of  $\mathcal{E}$ vanishes.
\begin{prop}\label{prop:EDdimfin}
For any compact $\mathcal{K}$ of $(\mathbb{R}_+^*)^n$, there  exist some constants $0<C_1<C_2$ such that for any $u\in\mathcal{K}$,  $$ C_1 \mathcal{E}(u)\le D(u) \le C_2 \mathcal{E}(u).$$
\end{prop}
\begin{proof}
In finite dimension, $D$ can be written as
$$D(u)=\sum_{i=1}^n u_i \left(r_i-\sum_{j=1}^nB_{ij}u_j\right)^2.$$
Adding that 
$r=B\bar u$, we also have:
$$\sum_{i=1}^n \left(r_i-\sum_{j=1}^nB_{ij}u_j\right)^2=\|B(u-\bar u)\|_2^2.$$
Then, for any $u\in \mathcal{K}\setminus\{\bar u\}$,
$$\inf_{u \in \mathcal{K}, i\leq n} u_i\leq  \frac{D(u)}{\|B(u-\bar u)\|_2^2}\leq \sup_{u \in \mathcal{K}, i\leq n} u_i.$$
When $\mathcal K\subset (\mathbb{R}_+^*)^n$ is compact, these bounds on $\mathcal K$ are positive  and finite. Adding that $B=(\sqrt{B})^2$ is diagonisable with positive eigenvalues,  $  \|B(u-\bar u)\|_2^2$ is also equivalent (up to positive constants) to 
$\|\sqrt{B}(u-\bar u)\|_2^2=2\mathcal E(u)$. This proves that $D$ and $\mathcal E$ are equivalent on $\mathcal K$ and completes the proof.
\end{proof}

In particular, we recover in the finite-dimensional case the exponential stability of the attractor $\bar{u}$, as for $u(t)$ solution of (\ref{eq:LotVolDimFin}), we have for some $C_1>0$ depending on $u(0)$:
$$\frac{\mathrm{d}\mathcal{E}(u(t))}{\mathrm{d}t}=-D(u(t))\le - C_1\mathcal{E}(u(t)).$$
The bound $D(u)\ge C_1\mathcal{E}(u)$ will be crucial in the next subsections as the concern will be to lower bound $D$ in the ring $\mathcal{B}_\varepsilon\setminus \mathcal{B}_{\varepsilon/2}$.  
\begin{rem}\label{rem:eps0}
The bound of Proposition \ref{prop:EDdimfin} is valid for $u$ belonging to some compact of $(\mathbb{R}_+^*)^n$. In fact we see that it is not really relevant to investigate on the exit time from $\mathcal{B}_\varepsilon$ if $\varepsilon$ is such that some $u\in \mathcal{B}_\varepsilon$ satisfies $u_i=0$ for some $i$.
We thus define:
$$\varepsilon_0:=\sup\{\varepsilon>0\;|\;\{u\;|\;\mathcal{E}(u)\le \varepsilon\}\subset(\mathbb{R}_+^*)^n\}.$$
In particular, for all $\varepsilon\in(0,\varepsilon_0)$, there exists some constant $0<C_1<C_2$ such that:
$$\forall u\in \mathcal{B}_\varepsilon,\quad C_1 \mathcal{E}(u)\le D(u) \le C_2 \mathcal{E}(u).$$
\end{rem}

\subsubsection{Exponential stability starting from a concentrated support}
Let us prove that starting with $\nu_0^K$ close to $\bar\xi$ and an initial support $\mathrm{supp}\left(\nu_0^K\right)$ close to $\mathrm{supp}(\bar\xi)$, the process stays close to $\bar \xi$ for a long time with high probability, i.e.
$$T^K(\varepsilon):=\inf\{t\ge0\;|\;\nu_t^K\notin \mathcal{B}_\varepsilon\}\ge e^{C_\varepsilon K}.$$
for some $C_\varepsilon>0$, with probability going to $1$ as $K$ goes to infinity.
To do this, we introduce the ring $\mathcal{R}_\varepsilon$ defined by $$\mathcal{R}_\varepsilon:=\mathcal{B}_\varepsilon\setminus \mathcal{B}_{\varepsilon/2}=:\left\{ \nu \in M(\mathcal X) \, : \,  \varepsilon/2<\mathcal E(\mu)\leq \varepsilon\right\}.$$ We recall from Proposition \ref{prop:evolE0} 
that the  evolution of energy $\mathcal{E}(\nu_t^K)$ given by $$\mathcal{E}(\nu_t^K)=\mathcal{E}(\nu_0^K)-\int_0^t \left(D(\nu_s^K)-\frac{1}{K}R(\nu_s^K)\right)\mathrm{d}s+M_t^K.$$

We  show in this section that the drift $D$ can be lower bounded as soon as the process is in the ring $\mathcal{R}_\varepsilon$. This makes the exit difficult for $\nu^K$. The exit then occurs after a time growing exponentially fast in $K$, corresponding to classical phenomena and large deviations events. Lower bounding $D$ is delicate  as we discussed earlier.  In the previous subsection we only used $D\ge 0$, which  provides sublinear scale for $T^K(\varepsilon)$. The fact that the support is now concentrated will allow to compare with finite-dimensional setting and get a positive lower bound for $D$ on $\mathcal{R}_\varepsilon$. \\

For this purpose, we introduce the projection $\pi^h$ defined by:
$$\pi^h(\nu)=\sum_{i=1}^n\nu(B_h(\bar x_i))\delta_{\bar x_i}.$$
Thus $\pi^h$ replaces
the measure on  $B_h(\bar x_i)$ by a Dirac mass at its center $\bar x_i$ with the mass $\nu(B_h(\bar x_i))$. In the next lemma, we quantify the distance between $\nu$ and $\pi^h(\nu)$ using the bounded-Lipschitz distance.
\begin{lem}\label{lem:approxWh}
 Let $h>0$  such that $B_h(\bar x_i)$ are pairwise disjoint.  Then  for any measure $\nu$ such that $\mathrm{supp}(\nu)\subset \mathcal{V}_h$, we have:
    $$\|\pi^h(\nu)-\nu\|_{\mathrm{BL}}\leq h\sqrt{p}\nu(\mathcal{X}).$$
\end{lem}
\begin{proof}
    Just observe that for $\varphi\in W^{1,\infty}(\mathcal{X})$, we have:
    $$\left|\nu(B_h(\bar x_i))\varphi(\bar x_i)-\int_{B_h(\bar x_i)}\varphi(x)\nu(\mathrm{d}x)\right|\le \sqrt{p}h\|\varphi'\|_{L^\infty} \nu(B_h(\bar x_i)).$$
    Then conclude by the triangle inequality.
\end{proof}

Let us recall from Lemma \ref{lem:lipschitz} that $\mathcal{E}$ and $D$ are Lipschitz-continuous with respect to $\|\cdot\|_{\mathrm{BL}}$. It  enables to approximate $\mathcal{E}(\nu_t^K)$ and $D(\nu_t^K)$ respectively by $\mathcal{E}(\pi^h(\nu_t^K))$ and $D(\pi^h(\nu_t^K))$.
Thanks to the lower-bound on $D$ from the finite-dimensional case of the previous part, it gives  a lower-bound on $D$ for any measure in $\mathcal{R}_\varepsilon$, supported in $\mathcal{V}_h$.
The key point is that for all $t\ge0$, $\mathrm{supp}(\nu_t^K)\subset\mathrm{supp}(\nu_0^K)$, which guarantees that the approximation is valid at any time, as soon as $\mathrm{supp}(\nu_0^K) \subset \mathcal{V}_h$.

\begin{prop}\label{prop:lowboundD} Assume \eqref{ass:1} and \eqref{ass:2}. Let $\varepsilon_0=\sup\{\varepsilon>0\;|\;\{u\in(\mathbb{R}_+)^n\;|\;\mathcal{E}(u)\le \varepsilon\}\subset(\mathbb{R}_+^*)^n\}$. Then there is $\beta>0$ such that for all $\varepsilon\in(0,\frac{2}{3}\varepsilon_0]$:
$$\inf\left\{D(\nu)  \,  : \, \nu\in\mathcal{R}_\varepsilon, \,  \mathrm{supp}(\nu)\subset\mathcal{V}_{\beta\varepsilon}\right\} \,  \ge \, \beta\varepsilon.$$
\end{prop}
\begin{proof}
Let $\varepsilon_0=\sup\{ \varepsilon>0 \,  , \, \{u\in(\mathbb{R}_+)^n\;|\;\mathcal{E}(u)\le \varepsilon\}\subset(\mathbb{R}_+^*)^n\}  >0\}$, $\varepsilon_1=\frac{5}{6}\varepsilon_0$, and $\varepsilon\in(0,\frac{2}{3}\varepsilon_0]$.\\
By Remark \ref{rem:eps0} (and Proposition \ref{prop:EDdimfin}), there exists $C_1$ such that:
$$\forall u\in \mathcal{B}_{\varepsilon_1}\cap\mathbb{R}^n,\quad D(u) \ge C_1 \mathcal{E}(u).$$
Let $m$ such that $B_{\varepsilon_0}\subset M_m(\mathcal{X})$. Let $h>0$ such that the balls $B_h(\bar x_i)$ are pairwise disjoint. Combining Lemma \ref{lem:approxWh} and \ref{lem:lipschitz}, we have for all $\nu\in M_m(\mathcal{X})$ such that $\mathrm{supp}(\nu)\subset\mathcal{V}_h$:
\begin{align*}
	&|\mathcal{E}(\nu)-\mathcal{E}(\pi^h(\nu))|\le Ch, \qquad 
	|D(\nu)-D(\pi^h(\nu))|\le Ch,
\end{align*}
for some constant $C$.

Note that $\pi^h(\nu)(\mathcal{X})=\nu(\mathcal{X})$, so our application of Lemma \ref{lem:lipschitz} is valid as soon as $\nu\in M_m(\mathcal{X})$.
Then for $\nu\in R_\varepsilon$, we have:
$$\left\{\begin{array}{l}
\mathcal{E}(\pi^h(\nu))\le \varepsilon+Ch,\\
\mathcal{E}(\pi^h(\nu))\ge \frac{\varepsilon}{2}-Ch.
\end{array}\right.$$
Thus for $h\le\frac{\varepsilon}{4C}$, we obtain:
$$\forall \nu\in \mathcal{R}_\varepsilon\;s.t.\;\mathrm{supp}(\nu)\subset\mathcal{V}_h,\quad \left\{\begin{array}{l}
\mathcal{E}(\pi^h(\nu))\le \frac{5}{4}\varepsilon\le \frac{5}{6}\varepsilon_0=\varepsilon_1,\\
\mathcal{E}(\pi^h(\nu))\ge \frac{\varepsilon}{2}-\frac{\varepsilon}{4}\ge\frac{\varepsilon}{4}.
\end{array}\right.$$

Now, as $\{u\in\mathbb{R}_+^n\;|\;\mathcal{E}(u)\le\varepsilon_1\}$ is a compact subset of $(\mathbb{R}_+^*)^n$, we obtain by Proposition \ref{prop:EDdimfin} some constant $C_1>0$ such that:
$$\forall \nu\in \mathcal{R}_\varepsilon\;s.t.\;\mathrm{supp}(\nu)\subset\mathcal{V}_h,\quad D(\pi^h(\nu))\ge C_1\mathcal{E}(\pi^h(\nu))\ge C_1\frac{\varepsilon}{4}.$$
If furthermore $h\le\frac{C_1\varepsilon}{8C}$, we  get:
$$\forall \nu\in \mathcal{R}_\varepsilon\;s.t.\;\mathrm{supp}(\nu)\subset\mathcal{V}_h,\quad D(\nu)\ge D(\pi^h(\nu))-Ch\ge C_1\frac{\varepsilon}{8}.$$

It comes that for $\varepsilon \le \frac{2}{3}\varepsilon_0$ and $h=\beta \varepsilon$ where $\beta=\min\left(\frac{1}{4C},\frac{C_1}{8C},\frac{C_1}{8}\right)$, we have:
$$\inf\left\{D(\nu)  \,  : \, \nu\in\mathcal{R}_\varepsilon, \,  \mathrm{supp}(\nu)\subset\mathcal{V}_h\right\} \,  \ge \, \beta\varepsilon.$$
\end{proof}
We can now conclude about the stability on exponential time scales.
\begin{prop}\label{prop:tempsexp} Assume \eqref{ass:1} and \eqref{ass:2}.\\Let $\varepsilon_0=\sup\{\varepsilon>0\;|\;\{u\in(\mathbb{R}_+)^n\;|\;\mathcal{E}(u)\le \varepsilon\}\subset(\mathbb{R}_+^*)^n\}$, and $\varepsilon\in(0,\frac{2}{3}\varepsilon_0)$.
Then there  exists $h>0$ and $C(\varepsilon)>0$ such that
    $$\inf_{\underset{\mathrm{supp}(\nu_0^K)\subset\mathcal{V}_h}{\nu_0^K\in \mathcal{B}_{\varepsilon/2}\cap\mathcal{M}^K}}\mathbb{P}_{\nu_0^K}\left(T^K(\varepsilon)\ge e^{C_\varepsilon K}\right)\underset{{K\rightarrow+\infty}}{\longrightarrow}1.$$
    Moreover, there is $\beta>0$ such that $h$ can be chosen as $h=\beta\varepsilon$, and there is $C>0$ such that $C(\varepsilon)$ can be chosen as $C(\varepsilon)=\varepsilon^2/C$ for $\varepsilon$ small enough. 
\end{prop}
\begin{proof}
Using Proposition \ref{prop:lowboundD}, we get some $h$ such that:
$$d:=\frac{1}{2}\inf_{\underset{\mathrm{supp}(\nu)\subset\mathcal{V}_h}{\nu\in\mathcal{R}_\varepsilon}}D(\nu)>0.$$
Furthermore, by Proposition \ref{prop:lowboundD}, it is possible to take $h=\beta\varepsilon$ for $\beta$ small enough and to get $d\ge\frac{\beta\varepsilon}{2}$.

Besides, decomposition (\ref{eq:evolE0}) of $\mathcal E$ writes for all $0\leq t_0\leq t$, 
$$\mathcal{E}(\nu_t^K)=\mathcal{E}(\nu_{t_0}^K)-\int_{t_0}^t\left(D(\nu_s^K)-\frac{R(\nu_s^K)}{K}\right)\mathrm{d}s+(M_t^K-M_{t_0}^K).$$
Consider $\nu_0^K\in \mathcal{B}_{\varepsilon/2}$ such that $\mathrm{supp}(\nu_0^K)\subset\mathcal{V}_h$. Then for all $t\ge0$,  $\mathrm{supp}(\nu_t^K)\subset\mathcal{V}_h$. We deduce that for any $t\in [0, T^K(\varepsilon)]$, $$\left\{\mathcal{E}(\nu_t^K)\ge\frac{\varepsilon}{2}\right\} \subset \left\{ D(\nu_t^K)\ge 2d\right\}.$$
Recall also  from \eqref{Rlocallybounded} that $|R(\nu_t^K)|\le C$ for some $C>0$ and for all $t\in[0,T^K(\varepsilon))$. Combining these three  facts,  we get a.s. for any $K\geq C/d$ and $0\leq s\leq t$,
\begin{align*}
\{ \forall r\in [s,t) : \nu_r^K\in \mathcal R_{\varepsilon}\}&\subset
\left\{ \forall r\in [s,t], \, D(\nu_r^K)\ge 2d \, \text{ and } \,  \frac{R(\nu_r^K)}{K}\leq d  \right\}\\
&\subset \left\{ \forall r\in [s,t],\;\mathcal{E}(\nu_r^K)-  \mathcal{E}(\nu_s^K)+d(r-s)\le M_r^K-M_s^K\right\}.
\end{align*}
We set $$\tau_0=\frac{\varepsilon}{2d}, \qquad T_0:=\sup\left\{t\in(0,T^K(\varepsilon)]\;|\;\mathcal E\left(\nu_t^K\right)\le\frac{\varepsilon}{2}\right\}.$$ 
Observe that $T_0\leq T^K(\varepsilon)<\infty$ since the population becomes extinct a.s. in finite time.
Then by definition, $\nu_r^K\in\mathcal{R}_\varepsilon$ for all $r\in[T_0,T^K(\varepsilon))$. Moreover, we see by equation \eqref{eq:sautsE} that jumps of $\mathcal{E}\left(\nu_t^K\right)$ are bounded by some constant times $1/K$. For $K$ large enough, it ensures
\[\mathcal{E}\left(\nu_{T_0}^K\right)-{\varepsilon}/{2}\le{\varepsilon}/{4}.\]
Now we apply Lemma \ref{lem:deterministe} from Appendix with $f(t)=\mathcal{E}(\nu_{T_0+t}^K)-{\varepsilon}/{2}$, $g(t)=M_{T_0+t}^K-M_{T_0}^K$, and $\alpha={\varepsilon}/{2}$. We get
\[M_{(T_0+\tau_0)\wedge T^K(\varepsilon)}^K-M_{T_0}\ge\frac{\varepsilon}{4}.\]
From this we deduce:
\begin{equation}\label{eq:claimfluc}
    \{T^K(\varepsilon)<t\}\subset\left\{\sup_{\underset{|r-s|\le \tau_0}{ r,s\le t\wedge T^K(\varepsilon)}}|M_s^K-M_r^K|\geq\frac{\varepsilon}{4}\right\}.
\end{equation}
Let us now check that we can find $C_{\varepsilon}$ such that
$$\mathbb P\left(\sup_{\underset{|r-s|\le \tau_0}{0\le r,s\le \exp(C_{\varepsilon}K)\wedge T^K(\varepsilon)}}|M_s^K-M_r^K|\geq\frac{\varepsilon}{4}\right)\stackrel{K\rightarrow \infty}{\longrightarrow} 0.$$
This can be achieved by decomposing the time interval $[0,\exp(C_{\varepsilon} K)]$ into time intervals of length $2\tau_0$. Indeed, suppose that $|M_s^K-M_r^K|\geq\frac{\varepsilon}{4}$ for $0<r<s$ with $s-r\le\tau_0$, then consider $j\in\mathbb{N}$ such that $j\tau_0\le r<s\le(j+2)\tau_0$. It comes that $\max\left(|M_r-M_{j\tau0}|,|M_s-M_{j\tau_0}|\right)\ge\frac{\varepsilon}{8}$ by the triangle inequality. Thus using union bound, we obtain:
\begin{align*}
&\mathbb P\left(\sup_{\underset{|r-s|\le \tau_0}{ r,s\le \exp(C_{\varepsilon}K)\wedge T^K(\varepsilon)}}|M_s^K-M_r^K|\geq\frac{\varepsilon}{4}\right)\\
&\qquad \le\sum_{j=0}^{\left\lfloor \exp(C_{\varepsilon} K)/\tau_0\right\rfloor}\mathbb{P}\left(\sup_{s\in [j\tau_0, (j+2)\tau_0)]}|M_{s\wedge T^K(\varepsilon)}^K-M_{j\tau_0\wedge T^K(\varepsilon)}^K|\ge\frac{\varepsilon}{8}\right).
\end{align*}
 Applying Lemma \ref{theo:mart-poiss} to the stopped martingale $(M_{s\wedge T^K(\varepsilon)}^K-M_{j\tau_0\wedge T^K(\varepsilon)}^K)_{s\in[j\tau_0;(j+1)\tau_0]}$ with $\lambda = \gamma K$ and $\gamma>0$ yields 
\begin{align*}
&\mathbb P\left(\sup_{\underset{|r-s|\le \tau_0}{ r,s\le \exp(C_{\varepsilon}K)\wedge T^K(\varepsilon)}}|M_s^K-M_r^K|\geq\frac{\varepsilon}{4}\right)\\
&\qquad \le4\left(\left\lfloor\frac{e^{C_{\varepsilon} K}}{\tau_0}\right\rfloor+1\right)e^{K(2\tilde\mu\tau_0 \tau\left(\gamma \tilde{H}\right)-\gamma\frac{\varepsilon}{8})}=4\left(\left\lfloor\frac{e^{C_{\varepsilon} K}}{\tau_0}\right\rfloor+1\right)e^{K(2\tilde\mu\tau_0 (\frac{\gamma^2\tilde H^2}{2}+o(\gamma^2))-\gamma \frac{\varepsilon}{8})},
\end{align*}
where $\tilde\mu$ and $\tilde{H}$ are fixed by parameters (involving $b$, $d$, $c$ and the mass of measures $\nu\in\mathcal{B}_{\varepsilon_0}$, which also belong to $M_m(\mathcal{X})$ for some fixed $m>0$).

Thus choosing the parameter $\gamma$ small enough, and considering $$C_\varepsilon=\frac{1}{2}\left(\gamma \frac{\varepsilon}{8}-\tilde \mu \tau_0(\gamma^2\tilde H^2+o(\gamma^2))\right)>0.$$ proves that the right hand side goes exponentially fast to 0 and completes the proof of the first part.

Moreover, since we have $d\ge\beta\varepsilon/2$ when $h=\beta\varepsilon$ for $\beta$ small enough and fixed before $\varepsilon$, the same proof holds with $\tau_0:=1/\beta$ which no longer depends on $\varepsilon$. Thus using the fact that $\tilde\mu$ and $\tilde{H}$ do not depend on $\varepsilon$ either as soon as $\varepsilon\le \varepsilon_0$, we see that we can take $\gamma=\gamma_0\varepsilon$ for $\gamma_0$ small enough to ensure that for $\varepsilon$ small enough we have:  $C_\varepsilon\ge\gamma_0\varepsilon^2/32$. This concludes the proof.
\end{proof}
Proposition \ref{prop:tempsexp} proves Theorem\ref{th:3phases}-$(iii)$.

\subsection{Proof of the main result}\label{subsec:proofofmainresult}

In this section we aim to express exit time results in terms of the BL norm instead of the energy. It consists in controlling the BL norm by the norm $\|.\|_c$. The next lemma shows that the topologies induced by the two norms are equivalent.\\
First, let us mention that we have a simple domination of $\|.\|_c$ by $\|.\|_\mathrm{BL}$. Indeed by definition of $\|.\|_c$ and $\|.\|_\mathrm{BL}$, see \eqref{def:W1}, we can notice
\[ \|\mu\|_c^2\le\|c[\mu]\|_{W^{1,\infty}}\|\mu\|_{\mathrm{BL}}.\]
Moreover we can also derive $\|c[\mu]\|_{W^{1,\infty}}\le \|c\|_{W^{2,\infty}}\|\mu\|_\mathrm{BL}$, so it comes:
\begin{equation}\label{eq:cleqBL}
    \|\mu\|_c\le\sqrt{\|c\|_{W^{2,\infty}}}\|\mu\|_\mathrm{BL}.
\end{equation}
The converse control is harder, but exists for positive measures as obtained in the following Lemma. Assumption \eqref{ass:1b} enables to get quantitative domination on $\|.\|_\mathrm{BL}$ by the energy.
\begin{lem}\label{lem:topo}
\begin{enumerate}  We have the following properties:
    \item[(i)]Assume \eqref{ass:1}. Then for any sequence $(\mu_k)_{k\in\mathbb{N}}\in (M(\mathcal{X}))^{\mathbb N}$ and $\mu\in M(\mathcal{X})$, the following equivalence holds:
$$\left(\|\mu_k-\mu\|_c\underset{k\rightarrow+\infty}{\longrightarrow}0\right)\textrm{ if and only if }\left(\|\mu_n-\mu\|_{\mathrm{BL}}\underset{n\rightarrow+\infty}{\longrightarrow}0\right).$$
In particular, we also have:
\[\left(\mathcal{E}(\mu_k)\underset{k\rightarrow+\infty}{\longrightarrow}0\right)\text{ if and only if }\left(\|\mu_k-\bar\xi\|_\mathrm{BL}\underset{k\rightarrow+\infty}{\longrightarrow}0\right).\]

    \item[(ii)] Assume \eqref{ass:1} and \eqref{ass:1b}. 
There  exists $C>0$ such that for any $\nu$ satisfying $\mathcal{E}(\nu)\le \frac{1}{2}$,
\begin{equation}\label{eq:controlBL_Energy}
\|\nu-\bar\xi\|_\mathrm{BL}\le \frac{C(1+\nu(\mathcal X)+\bar\xi(\mathcal{X}))}{\sqrt{\vert \log(2\mathcal{E}(\nu))\vert}}.
\end{equation}

\end{enumerate}
\end{lem}
See Section \ref{appendix:lemtopo} in the appendix for the proof of this lemma. Note that the main argument for equivalence of the topologies comes from the fact that we can restrict to measures with bounded mass. This observation also enables us to express an interpolation-type inequality in order to control $\|.\|_\mathrm{BL}$ by $\|.\|_\mathrm{TV}$ and $\|.\|_c$ (see Section \ref{appendix:lemtopo}). To illustrate this, we mention that the sequence of signed measures $(\mu_k)_k$ defined by $\mu_k(\mathrm{d}x)=k\cos(kx)\phi(x)\mathds{1}_{|x|\le1}\mathrm{d}x$, with $\phi\in\mathcal{C}_c^\infty(-1,1)$ a nonnegative and nonzero function, satisfies $\|\mu_k\|_c\rightarrow0$ while $(\|\mu_k\|_{\mathrm{BL}})_k$ is lower-bounded by a positive constant (in this case the masses are not bounded, indeed one can check that $\|\mu_k\|_\mathrm{TV}\underset{k\rightarrow+\infty}{\longrightarrow}+\infty$).

Now we have all ingredients to prove Corollary \ref{cor:mainresult}.

\begin{proof}[Proof of Corollary \ref{cor:mainresult}]
    Let $\varepsilon>0$, by Theorem \ref{th:3phases} $(iii)$, we consider $h=h(\varepsilon)$ and $C(\varepsilon)>0$ such that:
    \[\inf_{\underset{\mathrm{supp}(\nu_0^K)\subset\mathcal{V}_h}{\nu_0^K\in \mathcal{B}_{\varepsilon/2}\cap\mathcal{M}^K}}\mathbb{P}_{\nu_0^K}\left(\sup_{t\in\left[0,e^{C(\varepsilon) K}\right]}\mathcal{E}\left(\nu_t^K\right)\le\varepsilon\right)\underset{{K\rightarrow+\infty}}{\longrightarrow}1.\]
    Then we consider $\eta=\min(\eta(h),\varepsilon/2)$, where $\eta(h)=\eta(h(\varepsilon))$ is given by \ref{th:3phases} $(ii)$.
    By the Markov property, we can combine these two phases, and it comes:
    \[\inf_{\nu_0^K\in \mathcal{B}_{\eta/2}\cap\mathcal{M}^K}\mathbb{P}_{\nu_0^K}\left(\sup_{t\in\left[0,r(h)\log(K)+e^{C(\varepsilon) K}\right]}\mathcal{E}\left(\nu_t^K\right)\le\varepsilon\right)\underset{K\rightarrow+\infty}{\longrightarrow}1.\]
    Finally, let $C_0>0$ such that Theorem \ref{th:3phases} $(i)$ holds. Observe that for any $3\le t_1\le t_2$  such that $$C_0\frac{\log(t_1)}{t_1}\le\varepsilon \quad \text{and} \quad  C_0\frac{\log(t_2)}{t_2}\le\frac{\eta}{2},$$
  we obtain:
    \[\lim_{K\rightarrow+\infty}\mathbb{P}\left(\sup_{t\in\left[t_1,t_2+r(h)\log K+e^{C(\varepsilon) K}\right]}\mathcal{E}\left(\nu_t^K\right)\le\varepsilon\right)
=1.\]
by  combining the first phase with the two others thanks to Markov property.
We see that $t_1=\varepsilon^{-2}$ and $t_2=\eta^{-2}$ are suitable for $\varepsilon$ small enough. Theorem \ref{th:3phases} $(iii)$ indicates that we can take $C(\varepsilon)=\varepsilon^2/C$ for $C$ some $C>0$, if $\varepsilon$ is small enough. As $t_2+r(h)\log K+e^{C(\varepsilon) K}=\mathcal{O}\left(e^{\varepsilon^2 K/C}\right)$ when $\varepsilon$ is fixed and $K\rightarrow+\infty$, we then obtain \eqref{eq:resultE}, even if it means to increase $C>0$.

Now let $\delta>0$, by Lemma \ref{lem:topo}-$(i)$ we can fix some $\varepsilon>0$ such that:
$$\mathcal{B}_\varepsilon= \{\mu\in M(\mathcal{X})\;|\;\mathcal{E}(\mu)\le\varepsilon\}\subset\{\mu\in M(\mathcal{X})\;|\;\|\mu-\bar\xi\|_\mathrm{BL}\le\delta\}.$$
And \eqref{eq:resultBL} follows directly from \eqref{eq:resultE}, even if it means to increase $C$.

Finally, assuming \eqref{ass:1b}, we can apply \eqref{eq:controlBL_Energy} from Lemma \ref{lem:topo}-$(ii)$ to get some $C'>0$ such that for $\varepsilon$ small enough:
\[\forall \nu\in\mathcal{B}_\varepsilon,\quad\|\nu-\bar\xi\|_\mathrm{BL}\le\frac{C'}{\sqrt{-\log(\varepsilon)}}.\]
In particular, for $\delta$ small enough, we can consider $\varepsilon=\varepsilon(\delta)=\exp(-C'^2/\delta^2)$ which satisfies : $$\mathcal{B}_\varepsilon\subset\{\mu\in M(\mathcal{X})\;|\;\|\mu-\bar\xi\|_\mathrm{BL}\le\delta\}.$$
This shows \eqref{eq:resultBLquantifié},  up to a modification of $C$.
\end{proof}
It can be meaningful to estimate $t_2$, appearing in the proof. We recall that $\eta$ can be chosen as $\frac{1}{8\|c\|_\infty}\alpha_h^2$ and $h$ can be chosen as $\beta\varepsilon$ for $\beta$ small enough, by Theorem \ref{th:3phases}. On the other hand, $a-c[\bar\xi]$ reaches its maximum (which is $0$) on $\{\bar x_1,\dots,\bar x_n\}$. For instance,  as soon as $\alpha_h\sim\alpha h^2$ as $h\rightarrow 0$  for some $\alpha>0$, we get $\eta(h)\asymp\varepsilon^4$. We can then choose $t_2=\varepsilon^{-5}$ when $\varepsilon$ is small enough in accordance with Proposition \ref{prop:phase1}, since $\frac{\log(\varepsilon^{-5})}{\varepsilon^{-5}}=\varepsilon^5\log(\frac{1}{\varepsilon})=o(\eta(h))$.

\section{Examples and numerical simulations}\label{sec:Simu}

We consider $\mathcal{X}=[-1,1]$ and the following parameters, for $A>0$ and $x,y\in[-1,1]$: 
\[a(x)=A-x^2, \quad b(x)=a(x)+1,\quad d(x)=1,\quad c(x,y)=\frac{1}{1+(x-y)^2}.\]

Note that (\ref{ass:1}.$i-iv$) are satisfied ($b$ and $d$ can be extended $\mathbb{R}$ to bounded Lipschitz functions on $\mathbb{R})$, and (\ref{ass:1}.$v$) comes from the fact that the Fourier transform of $x\mapsto \frac{1}{1+x^2}$ is $t\mapsto \pi e^{-|t|}>0$ (see also end of Section~\ref{appendix:lemtopo}).
It has been shown in \cite[Section~5.2]{mischler:hal-00363138} that for $0< A<1$ it exhibits an ESD that is a Dirac mass, while for $1<A< 2$,  an ESD that is a sum of two Dirac masses exists. Note that \eqref{ass:1} implies the  uniqueness of these ESDs, as discussed in Section~\ref{subsec:stocproc}.

We choose the following limiting initial population (uniform trait distribution and total mass $1/2$):
\[\xi_0(\mathrm{d}x)=f_0(x)\mathrm{d}x\quad\text{with }\quad f_0(x)\equiv 1/4.\]

We then construct $\nu_0^K$ as follows: let $N_0^K=\lfloor K/2\rfloor$, and generate $(X_0^{1,K},\dots,X_0^{N_0^K,K})$ as a family of independent random variables distributed according the uniform law on $\mathcal{X}$. Note that Assumption \eqref{ass:3} is satisfied in our examples below, since the ESD is supported in $\mathcal X$, with $\mathcal{X}=[-1,1]$ for $A\in\{1/2,3/2\}$. We present below some simulation runs of the process, and describe qualitatively its dynamics. We refer to \cite{BansayeDeLaSalleRaoul2026software} for the Python code in this section, and an interactive web simulator is available at:\\ \url{https://vianneydls.github.io/metastability-structured-populations/}.

\subsection{A single-atom ESD}

In this section, we consider $A=1/2$. The corresponding ESD is then $\bar\xi=(1/2)\delta_0$. Indeed, $\bar \xi$ is the unique ESD, as can be seen from the following computation:
\[a(x)-c[\bar\xi](x)=\frac{-x^2}{2(1+x^2)}(2x^2+1).\]
We notice that $a-c[\bar\xi]$ only vanishes at $0$, which implies that Assumption~\eqref{ass:2} is satisfied. 

\medskip

\begin{figure}
    \centering
    \includegraphics[scale=0.32]{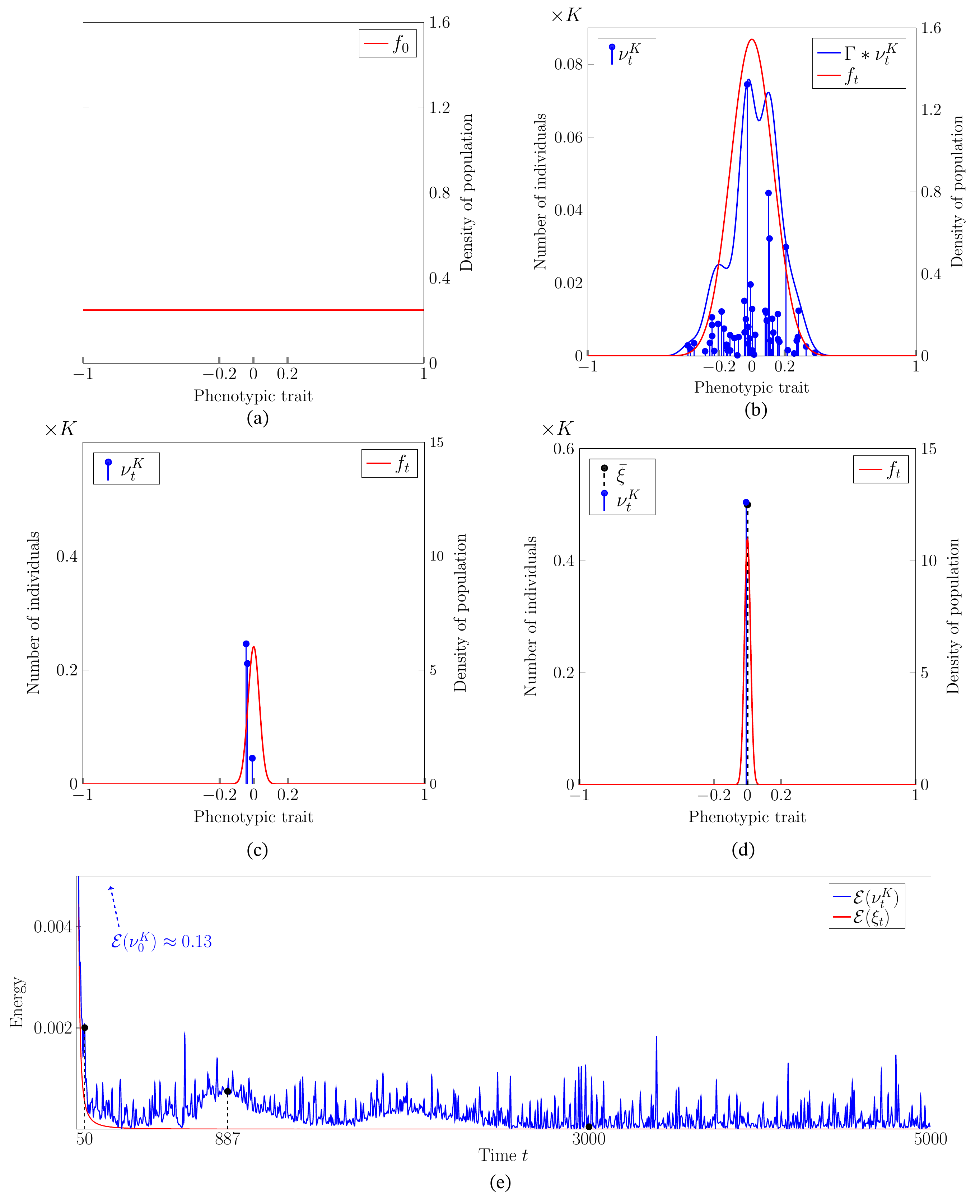}
    \caption{Simulation of the process $\nu_t^K$ with $K=10^4$ and $A=0.5$. $(a)$ (resp. $(b)$, $(c)$, $(d)$) represents the population at time $0$ (resp. $50$, $887$, $3000$). The empirical measure $\nu_t^K$ is represented by blue bars with heights representing the mass at each trait (i.e. the number of individuals divided by $K$), while the ESD $\bar\xi$ is represented by black dashed lines; the corresponding scale is on the left axis. In $(a)$ we do not represent $\nu_t^K$, because the uniformly distributed Dirac masses would not be readable. In $(b)$, we represent by a blue curve the convolution of $\nu_t^K$ with a Gaussian distribution $\Gamma$, which helps visualize $\nu_t^K$,  while the density $f_t$ of the deterministic solution $\xi_t$ of \eqref{eq:EDP} is represented by a red curve. The scale for the two curves is on the right axis. Notice that the y-scaling for (a,b) and (c,d) is different for better readability. $(e)$ represents the energy of the process for $t\in[0,5000]$.}\label{fig:1Dirac}
\end{figure}

In Figure \ref{fig:1Dirac}(a-d), we illustrate the result of one simulation of the stochastic process $\nu_t^K$ for $K=10^4$, as well as $f_t$, the solution of the deterministic integro-differential equation \eqref{eq:EDP2}. Figure \ref{fig:1Dirac}(e) represents the energy $t\mapsto \mathcal E(\nu_t^K)$ associated to the simulated process.

For short times, \textit{i.e.} $t\lesssim 100 $ (see  Figure \ref{fig:1Dirac}(a,b)), the empirical distribution $\nu_t^K$ is close to $f_t$, which is consistent with Phase~$1$ described in Section~\ref{subsec:phase1}. For larger times, the support of $\nu_t^K$ shrinks gradually to a neighbourhood of $\bar x_1=0$ (see Figure \ref{fig:1Dirac}(c)), which is coherent with Phase~$2$ described in Section~\ref{concentration}. Finally, the population stays close to $\bar\xi$ for a long time (see Figure \ref{fig:1Dirac}(d)), which corresponds to Phase~$3$ in Section~\ref{subsec:phase3}, before the population eventually becomes extinct. In Figure~\ref{fig:1Dirac}(e), we can see the energy $t\mapsto \mathcal E(\nu_t^K)$, which quickly becomes small, and then remains close to $0$, and  fluctuations are quickly attenuated.

\medskip

\medskip

When the diversity of traits is high (see Figure \ref{fig:1Dirac} (b)), a convolution of $\nu_t^K$ with a Gaussian function 
\[\Gamma : x\mapsto \frac{e^{-\frac{x^2}{2(0.05)^2}}}{\sqrt{2\pi(0.05)^2}},\]
facilitates visual comparison with the density $f_t$ of the deterministic solution $\xi_t$ of \eqref{eq:EDP}.

It is possible to compute the value of $\alpha_h$ (defined in \eqref{def:alpha_h}), and for $h=0.2$ and $K=10^4$, we get $\frac{2}{\alpha_h}\log K\approx887$. In the realization of the process that we represent in Figure \ref{fig:1Dirac}(c), we notice that for $t=887$, the population lies in $\mathcal{V}_h=(-h,h)$, which is coherent with the support concentration phenomenon described by Proposition~\ref{prop:extinct}.

\subsection{A two-atom ESD}
In this section we consider $A=3/2$. The corresponding ESD is then $\bar \xi= \rho(\delta_{\bar x_1}+\delta_{\bar x_2})$, with
\[-\bar x_1=\bar x_2=\frac{1}{4}\sqrt{-7+\sqrt{65}}, \quad \rho=\frac{1}{16}\left(37-3\sqrt{65}\right).\]

We can check that $\bar \xi$ is the unique ESD thanks to the following computation:
\[a(x)-c[\bar\xi](x)=-\frac{(1/2+x^2)(x^2-\bar x_1^2)^2}{1+2\bar x_1^2+2x^2+(\bar x_1^2-x^2)^2},\]
since $a(\bar x_i)-c[\bar\xi](\bar x_i)=0$ for $i\in\{1,2\}$, while $a(x)-c[\bar\xi](x)<0$ for $x\notin\{\bar x_1,\bar x_2\}$.

\begin{figure}
    \centering
    \includegraphics[scale=0.32]{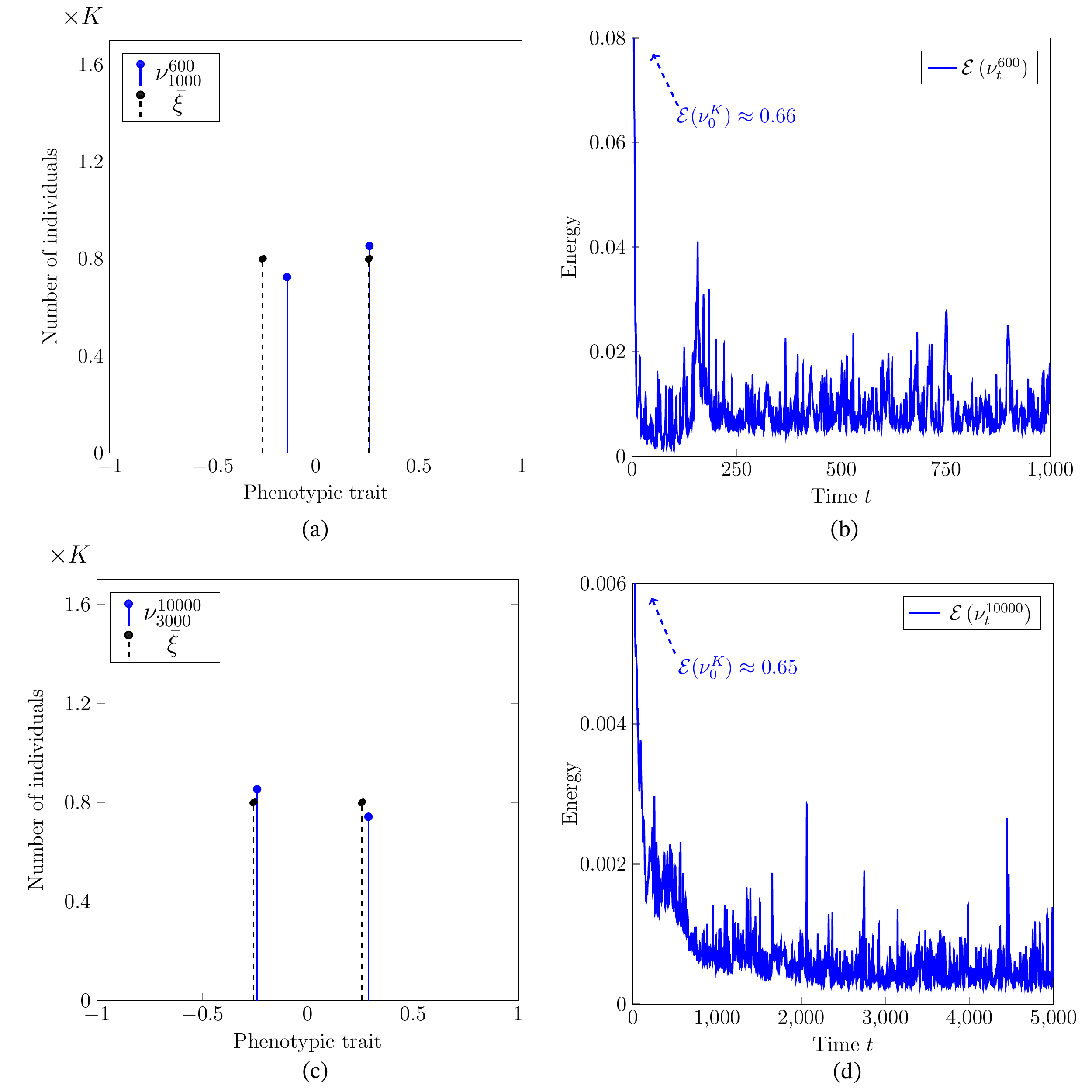}
    \caption{Simulations of the process $\nu_t^K$ with $A=1.5$ and $K\in\{600,10000\}$. $(a)$ represents the population at time $1000$ for $K=600$. The empirical measure $\nu_t^K$ is represented by blue bars with heights representing the mass at each trait (i.e. the number of individuals divided by $K$), while the ESD $\bar\xi$ is represented by black dashed lines; the corresponding scale is on the left axis. $(b)$ represents the  energy $\mathcal{E}(\nu_t^{600})$. $(c)$-$(d)$ represent the same quantities respectively, for final time $3000$ and $K=10^4$.}\label{fig:2Dirac}
\end{figure}

In Figure \ref{fig:2Dirac}(a,c), we represent two realizations of the process for these coefficients, when $K\in \{600,10^4\}$, and for a large time ($t=1000,3000$ respectively). When $K=600$, $\nu_t^K$ appears close to $\bar\xi$, and for $K=10^4$, we can see that it is even closer. Figure \ref{fig:2Dirac}(b,d) represents the energy $t\mapsto \mathcal E(\nu_t^K)$ associated with the two simulated processes: quickly, the energy becomes small, although it remains slightly away from the value $0$ because the support of $\nu_t^K$ does not contain $\bar x_1,\,\bar x_2$ (the same property holds for Figure~\ref{fig:1Dirac}, even though it is less visible).

\section{Discussion and perspectives}

In this work, we assumed that  the trait space $\mathcal X$ is compact. The traits we have in mind are phenotypic traits that can be measured on individuals and are assumed to be fully heritable \cite{visscher2008heritability}. In many cases, there is no obvious bound on the value of these phenotypic traits, but extreme trait values lead to high death rates. We believe it could be possible to extend our results to such unbounded spaces, controlling the population with large trait values through a subcritical branching process.
Models similar to ours, with the variable $x$ in noncompact spaces  appear as models for spatially structured populations. In that case, new behaviour may arise and new ingredients would be required.
We refer to the very active topic of propagation phenomena for nonlocal competition models, see e.g.  \cite{berestycki2009non,maillard2024branching}.  \\

Another interesting and largely open topic is the  description of genealogies of competitive populations with high diversity. In this work, we prove that on $\log K$ scales, the support of the trait distribution concentrates around the limiting equilibrium. We also prove that the process stays close to this equilibrium over exponential time scales. In forthcoming work, we are interested in describing the evolution of the support on  intermediate time scales, between $\log(K)$ and $\exp(CK)$. We would like to estimate the time scales of the most recent common ancestors and characterize the associated coalescent. This issue falls also in a stimulating area, describing genealogies of fluctuating populations in (limiting) infinite dimension. \\

Notice that mutations could be incorporated through a slight modification of our model, through an additional jump operator at birth. A related model was considered by Méléard and Champagnat \cite{ChampagnatMeleard2011,Champagnat2006}: under the right assumptions, including very rare mutations, a separation of time scales appears, and the dynamics of the model can be related to the theory of adaptive dynamics \cite{Metz1996,DieckmannLaw1996,Geritz1998}. The framework we have developed could bring new ideas to investigate situations where mutations are more frequent. Notice that if mutations are present, the monotonicity of the support of the empirical measure, which played a crucial role in Phase 3, will no longer hold, and new arguments would be needed. \\

 Trait-based models are often used to model ecosystems where many species are present, such as coral reefs \cite{carturan2020combining,darling2012evaluating} or tropical forests \cite{Herault2011,AubryKientz2013}. The different traits then correspond to different species -- rather than different phenotypes within one species -- and the parameters of these models can be estimated from field data. These models are used in particular to understand the observed species diversity, and investigate its dynamics in response to global change \cite{ruger2020demographic,carturan2020combining}. Getting closer to these applied models  would involve more complex models, such as a spatial variable and environmental heterogeneity, which provide interesting perspectives for extending the approach developed in this manuscript.
 
\section{Appendix}

\subsection{Stability estimate}
The following Lemma is used in the proof of Proposition \ref{prop:tempsexp}.

\begin{lem}\label{lem:deterministe}
Let $\alpha>0$ and $d>0$ and two functions $f:\mathbb{R}_+\rightarrow\mathbb{R}_+$ right-continuous, and $g:\mathbb{R}_+\rightarrow\mathbb{R}$, satisfying:
\[\forall t\ge0,f(t)-f(0)+d\times t\le g(t)\quad\text{with }f(0)\le\frac{\alpha}{2}\text{ and }g(0)=0.\]
Define $\tau=\frac{\alpha}{d}$ and $t_\alpha:=\inf\{t\ge 0\;|\;f(t)\ge\alpha\}$. Then we have:
\[g(\tau\wedge t_\alpha)\ge\frac{\alpha}{2}.\]
\end{lem}
\begin{proof}
First, notice that we have the following inequality:
\[g(\tau)\ge f(\tau)-f(0)+d\tau\ge-\frac{\alpha}{2}+\alpha=\frac{\alpha}{2}.\]
Secondly, we observe that for $t_\alpha<\infty$, we have $f(t_\alpha)\ge\alpha$ by right-continuity, hence:
\[g(t_\alpha)\ge f(t_\alpha)-f(0)\ge\alpha-\frac{\alpha}{2}=\frac{\alpha}{2}.\]
The result then comes directly with these two observations.
\end{proof}
\subsection{Comparison between $\|.\|_c$ and $\|.\|_\mathrm{BL}$}\label{appendix:lemtopo}

\begin{proof}[Proof of Lemma \ref{lem:topo}-$(i)$]

Let us consider a sequence $(\mu_k)_{k}$ of elements of $M(\mathcal{X})$ which converges to $\mu\in M(\mathcal{X})$ for the norm $\|.\|_c$. In particular, the sequence $(\|\mu_k\|_c)_{k}$ is bounded, and by \ref{MasseLeqc},
 $(\mu_k(\mathcal{X}))_{k}$ is bounded too.
Thus there exists a subsequence $(\mu_{k_j})_{j}$ that converges to some limit $\nu$ for the weak-*topology of measures. Then $(\mu_{k_j})_j$ converges to $\nu$
 with respect to the norm $\|.\|_{\mathrm{BL}}$,    see \cite{dudley1966convergence}, Theorem~6, or \cite{villani2009optimal} for details. By \eqref{eq:cleqBL}, we get that $(\mu_{k_j})_j$ converges to $\nu$ with respect to the norm $\|. \|_c$. This forces $\mu=\nu$  by identification of limits and  $(\mu_{k_j})_j$ converges to $\mu$ for norm
$\|.\|_{\mathrm{BL}}$. Since the argument works for any subsequence of $(\mu_{k})_k$, we get that
$(\mu_{k})_k$ converges to $\mu$ for norm
$\|.\|_{\mathrm{BL}}$. It concludes the proof of the first part of $(i)$ since the reverse implication is a direct consequence of \eqref{eq:cleqBL}.

Now let us prove the second part.
Suppose that $\lim_{k\rightarrow+\infty}\mathcal{E}(\mu_k)=0$. By inequality \eqref{eq:Egeqc}, we get that $\lim_{k\rightarrow+\infty}\|\mu_k-\bar\xi\|_c=0$. So by what precedes, we obtain $\lim_{k\rightarrow+\infty}\|\mu_k-\bar\xi\|_\mathrm{BL}=0$.\\
Now suppose that $\lim_{k\rightarrow+\infty}\|\mu_k-\bar\xi\|_\mathrm{BL}=0$. In particular, we have $\lim_{k\rightarrow+\infty}\mu_k(\mathcal{X})=\bar\xi(\mathcal X)$. Since the mass are bounded, we can apply Lemma \ref{lem:lipschitz} which states Lipschitz continuity of $\mathcal{E}$, and we get for some $C>0$:
\[\mathcal{E}(\mu_k)=|\mathcal{E}(\mu_k)-\mathcal{E}(\bar\xi)|\le C\|\mu_k-\bar\xi\|_\mathrm{BL}\underset{k\rightarrow+\infty}{\longrightarrow}0.\]

\end{proof}

\begin{lem}\label{lem:decompinterp} Assume \eqref{ass:1} with $c(x,y)=\kappa_c(x-y)$, where $\kappa_c\in L^1(\mathbb{R}^p,\mathbb{R})$ and $\inf_{B_R(0)}\widehat\kappa_c>0$ for all $R>0$. Then there is some $C_\mathcal{X}>0$ such that for all $R>0$ we have:
\begin{equation}\label{eq:controlBL}
\|\mu\|_{\mathrm{BL}}\le C_\mathcal{X}\left(\frac{\|\mu\|_{\mathrm{TV}}}{R}+\frac{\|\mu\|_c}{\inf_{B_R(0)}\sqrt{\widehat \kappa_c}}\right).
\end{equation}
\end{lem}
\begin{proof}
    Let $\varphi\in W^{1,\infty}(\mathbb{R}^p)$ such that $\|\varphi\|_\infty\le 1$ and $\|\varphi'\|_\infty\le1$. We write for all $b$ such that $c[b]$ is well defined:
\begin{equation}\label{eq:decompinterp}
    \langle\mu,\varphi\rangle=\langle\mu,\varphi-c[b]\rangle+\langle\mu,c[b]\rangle.
\end{equation}
Let $A>0$ such that $\mathcal X\subset B_A(0)$. Up to replacing $\varphi$ by $\tilde\varphi : x\mapsto(\varphi(x)\wedge e^{A-\|x\|})\vee (-e^{A-\|x\|})$ (we still have $\|\tilde\varphi\|_{W^{1,\infty}}\le 1$, and $\langle\mu,\tilde\varphi\rangle=\langle\mu,\varphi\rangle$), we can assume that we have $|\varphi(x)|\le e^{A-\|x\|}$ for all $x\in\mathbb{R}^p$. In particular $\widehat\varphi$ is well defined.
 Now let $R>0$, and consider $\chi_R=\chi\left(\frac{.}{R}\right)$ where $\chi\in\mathcal{C}_c^{\infty}$, $\|\chi\|_{\infty}\le1$, $\chi(0)=1$, and $\mathrm{supp}(\chi)\subset B_1(0)$. We define $\varphi_R=\mathcal F^{-1}(\chi_R)\ast\varphi$, so that we have: $\widehat{\varphi_R}=\chi_R\widehat\varphi$.\\
 We now estimate the error between $\varphi$ and $\varphi_R$.
 Notice that for all $x\in\mathbb{R}^p$, we have:
  $$\int_{\mathbb{R}^p}\mathcal{F}^{-1}(\chi_R)(x-y)\mathrm{d}y=\int_{\mathbb{R}^p}\mathcal{F}^{-1}(\chi_R)(y)\mathrm{d}y=\widehat{\mathcal{F}^{-1}(\chi_R)}(0)=\chi_R(0)=1.$$
  Thus, we deduce for all $x\in\mathcal{X}$,
  \begin{align*}
  	|\varphi_R(x)-\varphi(x)|&=\left|\int_{\mathbb{R}^p}\mathcal{F}^{-1}(\chi_R)(x-y)(\varphi(y)-\varphi(x))\mathrm{d}y\right|\\
  	&\le \int_{\mathbb{R}^p}|\mathcal{F}^{-1}(\chi_R)(x-y)|\;\|x-y\|\mathrm{d}y=\int_{\mathbb{R}^p}|\mathcal{F}^{-1}(\chi_R)(y)|\|y\|\mathrm{d}y.
  \end{align*}
Besides,  for all $y$,
  $$\mathcal{F}^{-1}(\chi_R)(y)=\frac{1}{(2\pi)^p}\int_{\mathbb{R}^p}e^{i\langle y,t\rangle}\chi\left(\frac{t}{R}\right)\mathrm{d}t=\frac{1}{(2\pi)^p}\int_{\mathbb{R}^p}e^{i\langle y,Rt\rangle}\chi(t)R^p\mathrm{d}t=R^p\mathcal{F}^{-1}(\chi)(Ry).$$
We get
\begin{equation}\label{eq:ineq_cutoff}
\|\varphi-\varphi_R\|_\infty\le
\frac{1}{R}\int_{\mathbb{R}^p}|\mathcal{F}^{-1}(\chi)(u)|\|u\|\mathrm{d}u.
\end{equation}
Let $C:=\int_{\mathbb{R}^p}|\mathcal{F}^{-1}(\chi)(x)|\|x\|\mathrm{d}x$.   Observe that $C<\infty$ since $\chi\in\mathcal{S}({\mathbb{R}^p})$ and so is $\mathcal{F}^{-1}(\chi)$. Then it comes by \eqref{eq:decompinterp}:
 $$\langle\mu,\varphi\rangle\le
 \frac{C}{R}\|\mu\|_{\mathrm{TV}}+\langle\mu,\varphi_R-c[b]\rangle+\langle\mu,c[b]\rangle.$$
 Then take $b=\mathcal{F}^{-1}\left(\frac{\widehat{\varphi_R}}{\widehat{\kappa_c}}\right)$ so that $c[b]=\varphi_R$ and the second term vanishes. We also notice that $|\langle\mu,c[b]\rangle|=|\langle\mu,b\rangle_c|\le\|\mu\|_c\|b\|_c$, while
 \begin{align*}
 \|b\|_c^2=\langle c[b],b\rangle_{L^2}=\frac{1}{(2\pi)^p}\langle \widehat{\kappa_c}\hat b,\hat b\rangle_{L^2}
  =\frac{1}{(2\pi)^p}\int_{B_R(0)}\frac{|\widehat\varphi(\xi)|^2}{\widehat{\kappa_c}(\xi)}|\chi_R(\xi)|^2\mathrm{d}\xi.
 \end{align*}
 Now, using \eqref{ass:1b} and $\|\chi\|_\infty\le 1$, we get:
 \[\|b\|_c^2\le\frac{1}{(2\pi)^p\inf_{B_R(0)}\widehat{\kappa_c}}\|\widehat\varphi\|_{L^2}^2=\frac{1}{\inf_{B_R(0)}\widehat{\kappa_c}}\|\varphi\|_{L^2}^2
 \le \frac{\|e^{A-\|.\|}\|^2_{L^2}}{\inf_{B_R(0)}\widehat{\kappa_c}}.\]
 And this concludes.
\end{proof}

We use this latter result to prove Lemma \ref{lem:topo}-$(ii)$. We also want to mention that one can derive from Lemma \ref{lem:decompinterp} an interpolation-type inequality which provides a control for $\|.\|_\mathrm{BL}$ from $\|.\|_\mathrm{TV}$ and $\|.\|_c$. These two facts form the following proposition.

\begin{prop}\label{prop:interp}
    Assume \eqref{ass:1} and \eqref{ass:1b}.
    \begin{itemize}
        \item[(i)] There  exists $C>0$ such that for any $\nu$ satisfying $\mathcal{E}(\nu)\le \frac{1}{2}$,
        \begin{equation}
            \|\nu-\bar\xi\|_\mathrm{BL}\le \frac{C(1+\nu(\mathcal X)+\bar\xi(\mathcal{X}))}{\sqrt{\vert \log(2\mathcal{E}(\nu))\vert}}.
        \end{equation}
        \item[(ii)] There exists $C>0$ such that for all $\mu\in M^s(\mathcal{X})$,
        \begin{equation}\label{eq:interpo}
            \|\mu\|_\mathrm{BL}\le C\|\mu\|_\mathrm{TV}\left(\mathds{1}_{\|\mu\|_\mathrm{TV}\le e\|\mu\|_c}+\frac{1}{\sqrt{\log\left(\frac{\|\mu\|_\mathrm{TV}}{\|\mu\|_c}\right)}}\mathds{1}_{\|\mu\|_\mathrm{TV}> e\|\mu\|_c}\right).
        \end{equation}
        In particular, this implies that for all sequence of signed measures $(\mu_k)_k$, if\\$(\max(\|\mu_k\|_c,\|\mu_k\|_\mathrm{TV}))_k$ is upper bounded and $(\min(\|\mu_k\|_c,\|\mu_k\|_\mathrm{TV}))_k$ tends to $0$ as\\$k\rightarrow+\infty$, then $\lim_{k\rightarrow+\infty}\|\mu_k\|_\mathrm{BL}=0$.
    \end{itemize}
\end{prop}
\begin{proof}
    By \eqref{ass:1b} and Lemma \ref{lem:decompinterp}, it comes for all $R>0$ and any $\mu\in M^s(\mathcal X)$:
  $$\|\mu\|_{\mathrm{BL}}\le C_\mathcal{X}\left(\frac{\|\mu\|_{\mathrm{TV}}}{R}+ e^{R^2/2}\|\mu\|_c\right).$$
  Apply this to $\mu=\nu-\bar\xi$, and $R=\sqrt{-\log(\|\mu\|_c)}$ for $\nu\in \mathcal B_{1/2}$ (thus we have $\|\mu\|_c\le\sqrt{2\mathcal{E}}\le 1$ by \eqref{eq:Egeqc}). We obtain:
  \[\|\nu-\bar\xi\|_{\mathrm{BL}}\le C_\mathcal{X}\left(\frac{\|\nu-\bar\xi\|_{\mathrm{TV}}}{\sqrt{-\log(\|\nu-\bar\xi\|_c)}}+ \sqrt{\|\nu-\bar\xi\|_c}\right).\]
  Using $\|\nu-\bar\xi\|_\mathrm{TV}\le\nu(\mathcal X)+\bar\xi(\mathcal X)$, $\|\nu-\bar\xi\|_c\le\sqrt{2\mathcal{E}(\nu)}$ and $x\le\frac{1}{-\log(x)}$ on $(0,1)$ proves item $(i)$.

  To prove item $(ii)$, we use \eqref{eq:controlBL} to write:
  \[\|\mu\|_{\mathrm{BL}}\le C_\mathcal{X}\|\mu\|_{\mathrm{TV}}\left(\frac{1}{R}+ e^{R^2/2}\frac{\|\mu\|_c}{\|\mu\|_{\mathrm{TV}}}\right).\]
  Then we take $R=\sqrt{-\log\left(\frac{\|\mu\|_c}{\|\mu\|_{\mathrm{TV}}}\right)}$ for $\|\mu\|_c\le e^{-1}\|\mu\|_\mathrm{TV}$ which gives:
  $$\|\mu\|_{\mathrm{BL}}\le C_\mathcal{X}\|\mu\|_{\mathrm{TV}}\left(\frac{1}{\sqrt{-\log\left(\frac{\|\mu\|_c}{\|\mu\|_{\mathrm{TV}}}\right)}}+ \left(\frac{\|\mu\|_c}{\|\mu\|_{\mathrm{TV}}}\right)^{1/2}\right)\le 2C_\mathcal{X}\|\mu\|_{\mathrm{TV}}\frac{1}{\sqrt{-\log\left(\frac{\|\mu\|_c}{\|\mu\|_\mathrm{TV}}\right)}},$$
  using again $x\le\frac{1}{-\log(x)}$ on $(0,1)$.
  Besides, by definition we have $\|\mu\|_\mathrm{BL}\le\|\mu\|_\mathrm{TV}$, so adding the case where $\|\mu\|_c>e^{-1}\|\mu\|_\mathrm{TV}$ we get \eqref{eq:interpo}.

  Finally, notice that for all $y>0$, the function $\left(x\mapsto\frac{x}{\sqrt{\log(x/y)}}\right)$ is increasing on $[\sqrt{e}y,+\infty)$. By \eqref{eq:interpo}, it comes for all $M>0$ and $\mu$ such that $\|\mu\|_\mathrm{TV}\le M$:
  \begin{equation}\label{eq:BLleqc}
      \|\mu\|_\mathrm{BL}\mathds{1}_{\|\mu\|_\mathrm{TV}> e\|\mu\|_c}\le C\frac{M}{\sqrt{\log(M/\|\mu\|_c)}}.
  \end{equation}
  Now let $(\mu_k)_k$ be a sequence of signed measures on $\mathcal{X}$, and suppose that for any $k\in\mathbb{N}$,\\$\;(\max(\|\mu_k\|_c,\|\mu_k\|_\mathrm{TV}))\le M$, for some $M>0$, and that $(\min(\|\mu_k\|_c,\|\mu_k\|_\mathrm{TV}))_k$ tends to $0$ as $k\rightarrow+\infty$. Let $\varphi:\mathbb{N}\rightarrow\mathbb{N}$ strictly increasing such that $\|\mu_{\varphi(k)}\|_\mathrm{TV}$ converges to some $l>0$. If $l=0$ then we know that $\|\mu_{\varphi(k)}\|_\mathrm{BL}\underset{k\rightarrow+\infty}{\longrightarrow}0$, since $\|\mu_{\varphi(k)}\|_\mathrm{BL}\le\|\mu_{\varphi(k)}\|_\mathrm{TV}$. If $l>0$, then by assumption $\|\mu_{\varphi(k)}\|_c$ tends to zero and for $k$ large enough we have $\|\mu_{\varphi(k)}\|_\mathrm{BL}\le e\|\mu_{\varphi(k)}\|_\mathrm{TV}$, so using \eqref{eq:BLleqc}, we can also conclude that $\|\mu_{\varphi(k)}\|_\mathrm{BL}$ tends to $0$. It then comes that $\|\mu_k\|_\mathrm{BL}$ tends to $0$, otherwise we could find a subsequence where $\|\mu_k\|_\mathrm{BL}$ is lower-bounded by a positive number and $\|\mu_k\|_\mathrm{TV}$ is converging which contradicts the preceding argument.
\end{proof}

Note that Assumption \eqref{ass:1b} is motivated by the
Gaussian case where $\widehat\kappa_c$ is still a Gaussian, since it gives a standard kernel $c$ and $\kappa_c$ decays relatively rapidly. But applying Lemma \ref{lem:decompinterp} for other kernels can give better estimates whenever $\widehat{\kappa_c}$ decays more slowly. For instance we can consider the kernel used for simulations in Section \ref{sec:Simu}. In this case we have $\kappa_c(x)=\frac{1}{1+x^2}$ and $\widehat{\kappa_c}(t)=\pi e^{-|t|}$, which decays more slowly than a Gaussian function. By adapting the method used for the proof of Proposition \ref{prop:interp}-$(ii)$, we can get for $\nu\in\mathcal{B}_{1/2}$:
\[\|\nu-\bar\xi\|_\mathrm{BL}\le \frac{C(1+\nu(\mathcal X)+\bar\xi(\mathcal{X}))}{\vert \log(2\mathcal{E}(\nu))\vert}.\]

$\newline$

\noindent {\bf Declaration of AI use.} The authors used ChatGPT to produce a report before the submission of the manuscript to arXiv. Its main contribution was a simplification of the proof of Proposition~\ref{prop:extinct}, specifically inequality \eqref{eq:chatGPT}. ChatGPT has also been used to transform our simulation code into the user-friendly version that we provide on GitHub.

\medskip

\noindent {\bf Acknowledgements.} The authors are very grateful to Nicolas Champagnat and Pierre Monmarch\'e for 
stimulating and fruitful discussions on this topic. This work  was partially funded by the Chair “Mod\'elisation Math\'ematique et Biodiversit\'e" of VEOLIA-École Polytechnique-MNHN-F.X. and by the European Union (ERC, SINGER, 101054787).  Views and opinions expressed are however those of the author(s) only and do not necessarily reflect those of the European Union or the European Research Council. Neither the European Union nor the granting authority can be held responsible for them.

\printbibliography

\end{document}